\documentclass[11pt,a4paper]{article}

\usepackage[T1]{fontenc}
\usepackage[utf8]{inputenc}
\usepackage[margin=30mm,top=28mm,bottom=29mm,headheight=14pt,headsep=8mm]{geometry}
\usepackage{amsmath,amsthm,mathtools}
\usepackage{amssymb,mathptmx,tgtermes}
\usepackage{microtype,needspace,mathrsfs}
\usepackage{enumitem,fancyhdr,booktabs,array}
\usepackage{xcolor,tikz}
\usetikzlibrary{arrows,calc,positioning}
\usepackage[font=small,labelfont=sc,labelsep=period]{caption}
\definecolor{ink}{HTML}{172F3C}
\definecolor{teal}{HTML}{0B5D60}
\definecolor{copper}{HTML}{974B29}
\definecolor{linkink}{HTML}{114863}
\usepackage[unicode,bookmarksnumbered,bookmarksopen,bookmarksopenlevel=1,
  colorlinks=true,linkcolor=linkink,citecolor=linkink,urlcolor=linkink]{hyperref}
\usepackage{bookmark}
\hypersetup{pdftitle={Projective circle packings in a prescribed conformal class},
  pdfsubject={A proposed proof of the Kojima--Mizushima--Tan conjecture},
  pdfkeywords={circle packings, complex projective structures, Teichmuller space},
  pdfauthor={Shengyu Li and Xingran Xiang}}
\newtheorem{theorem}{Theorem}[section]
\newtheorem{lemma}[theorem]{Lemma}
\newtheorem{proposition}[theorem]{Proposition}

\numberwithin{equation}{section}
\providecommand{\C}{}
\renewcommand{\C}{\mathbb C}
\newcommand{\R}{\mathbb R}
\newcommand{\ii}{\mathrm i}
\newcommand{\T}{\mathcal T}
\newcommand{\calP}{\mathcal P}
\newcommand{\calD}{\mathcal D}
\newcommand{\calS}{\mathcal S}
\newcommand{\calU}{\mathcal U}
\newcommand{\calH}{\mathcal H}
\newcommand{\calX}{\mathcal X}
\newcommand{\calM}{\mathcal M}
\newcommand{\calK}{\mathcal K}
\newcommand{\re}{\operatorname{Re}}
\newcommand{\im}{\operatorname{Im}}
\newcommand{\dd}{\mathrm d}
\newcommand{\M}{M\"obius}
\newcommand{\CP}{\mathbb{CP}^{1}}
\newcommand{\norm}[1]{\lVert#1\rVert}
\DeclareMathOperator{\Area}{area}
\DeclareMathOperator{\conv}{conv}
\DeclareMathOperator{\sgn}{sgn}
\DeclareMathOperator{\Image}{im}
\DeclareMathOperator{\Int}{int}
\DeclareMathOperator{\dev}{dev}

\setlist{topsep=4pt,itemsep=2pt,parsep=0pt,leftmargin=2.25em}
\setlist[enumerate,1]{label=\textup{(\arabic*)},ref=\arabic*}
\setlist[itemize,1]{label=$\bullet$}
\allowdisplaybreaks[1]
\fancypagestyle{first}{\fancyhf{}\fancyfoot[C]{\small\thepage}}

\newcommand{\firstauthor}{Shengyu Li}
\newcommand{\secondauthor}{Xingran Xiang}
\newcommand{\paperauthor}{\firstauthor{} and \secondauthor}
\newcommand{\paperaddress}{School of Mathematics and Statistics, and Hunan Provincial University Key Laboratory for Big Data Analysis and Application, Hunan First Normal University, Changsha 410205, Hunan, P.~R.~China.}
\newcommand{\firstemail}{lishengyu@hnu.edu.cn}
\newcommand{\secondemail}{xiangxingran325@163.com}
\newcommand{\authormail}[1]{\href{mailto:#1}{\texttt{#1}}}
\newcommand{\paperdate}{December 13, 2026}

\begin{document}
\thispagestyle{first}
\pdfbookmark[0]{Projective circle packings in a prescribed conformal class}{title}
\begin{center}
  {\LARGE\bfseries Projective circle packings\\in a prescribed conformal class\par}
  \smallskip
  {\large\paperauthor\par}
  \smallskip
  {\small\itshape Preprint\quad \quad\paperdate\par}
\end{center}
\begin{abstract}
Let \(S\) be a closed oriented surface of genus at least two and let \(\tau\) be a triangulation whose lift to the universal cover is simplicial. We propose a proof of the triangulation case of the Kojima--Mizushima--Tan conjecture. The projection from marked projective circle packings with nerve \(\tau\) to Teichm\"uller space is a diffeomorphism. A Hermitian form on variations of the projective structure and the points of tangency gives local invertibility and a common local degree on all components. We prove strict definiteness of its contact block by deleting lifted points of tangency and applying mass transport. We compare absolute degrees under diagonal flips and face insertions, reducing the global computation to a one-vertex triangulation.
\end{abstract}
\begingroup\small
\par
\endgroup

\section{Introduction}\label{sec:intro}

Let \(S\) be a closed oriented surface of genus \(g\ge 2\). Fix a triangulation \(\tau\) of \(S\) whose lift to the universal cover is simplicial. Such a triangulation is called quasi-simplicial in \cite[Definition~2.15 and Lemma~2.16]{BW}. In particular, \(\tau\) may have loops and multiple edges. Given a conformal structure on \(S\), is there a unique compatible complex projective structure together with a circle packing of nerve \(\tau\)?

A complex projective structure is an atlas of charts in \(\CP\) with \M{} transition maps. Continuing a chart to the universal cover \(X\) gives a developing map. A round disk in \(X\) is a relatively compact open set mapped bijectively onto one side of a circle by this map. For a locally finite, deck-invariant family of round disks \(D_v\) with disjoint interiors, an \emph{interstice} is a component of
\[
                    X\setminus\bigcup_v\overline{D_v}.
\]
We call the family a \emph{packing} if the closure of each interstice is a topological disk bounded by three arcs of distinct lifted circles meeting at three tangencies. Its nerve has a vertex for each disk, an edge for each tangency and a face for each interstice, modulo deck transformations. Distinct points on the boundary of a lifted disk may project to the same point of \(S\).

Let \(\calP_\tau\) denote the space of pairs consisting of a marked projective structure and a packing whose nerve is isotopic to \(\tau\). We identify pairs by projective isomorphisms isotopic to the identity. Taking the underlying conformal structure defines a map to the Teichm\"uller space of \(S\),
\[
                  \pi_\tau:\calP_\tau\longrightarrow\T(S).
\]
Kojima, Mizushima and Tan \cite{KMT1,KMT2} conjectured that this map is a homeomorphism. We consider the triangulation formulation of \cite[Conjecture~1.6]{SY} with the convention above. In \cite[Definition~1.2]{SY} an embedded disk is the image of a closed disk on which the covering \(X\to S\) is injective. Here we require this injectivity only on the interior. For instance, in a one-vertex packing the two ends of each loop correspond to distinct points of the same lifted circle that project to a single contact.

\begin{theorem}\label{thm:main}
For every \(\tau\) with simplicial lift, \(\pi_\tau\) is a diffeomorphism onto \(\T(S)\).
\end{theorem}

Thus the conformal structure determines both the projective structure and the packing, with no restriction on the vertex degrees. The quadrilateral used in Sections~\ref{sec:compact} and~\ref{sec:degree} serves only to compare two triangulations. The statement does not address general polygonal decompositions or prescribed intersection angles \cite[Conjecture~1.1 and Question~1.13]{SY}.

\subsection{Earlier results}
For a one-vertex triangulation, Kojima, Mizushima and Tan proved that the cross ratio parameter space is homeomorphic to \(\R^{6g-6}\) \cite[Main Theorem~2(i)]{KMT1} and that the projection to Teichm\"uller space is proper \cite[Theorem~1.1]{KMT2}. Dannenberg \cite[Theorem~1.2]{Dan} extended properness to unilink triangulations, in which the two vertices opposite each lifted edge project to the same vertex of \(S\). Schlenker and Yarmola \cite[Theorems~1.7 and~1.14]{SY} established properness for circle packings and Delaunay circle patterns. We need compactness also when a single quadrilateral interstice can acquire either diagonal.

Bonsante and Wolf \cite[Theorems~1.1 and~7.1]{BW} proved that \(\calP_\tau\) is smooth of dimension \(6g-6\) and that its holonomy map is an immersion. This excludes infinitesimal deformations fixing the projective structure. Fixing only the conformal structure still allows a variation represented by a holomorphic quadratic differential.

On the torus, Lam \cite[Theorem~1.4]{LamT} obtained a homeomorphism for Delaunay patterns. He credits Tianqi Wu with the degree argument for the covering away from the exceptional points. In higher genus, Schlenker \cite[p.~2]{Sch} reports a proof by Bonsante and Wolf when all vertex degrees are \(2\) modulo \(4\), citing a personal communication from Bonsante. For the dual problem of prescribing the cusped hyperbolic metric, see Lam and Lutz \cite[Section~1.3]{LL}.

\subsection{From local rigidity to uniqueness}
A proper local diffeomorphism onto \(\T(S)\) has one sheet on each connected component of its domain since \(\T(S)\) is simply connected. Schlenker and Yarmola \cite[p.~2]{SY} suggested combining properness and a degree argument to prove existence. For uniqueness one must also control cancellation. If \(n_+\) and \(n_-\) count solutions of positive and negative local degree over a regular value and \(|n_+-n_-|=1\), then
\[
                    n_++n_-=1+2\min(n_+,n_-).
\]
When the absolute degree is one, uniqueness is therefore equivalent to agreement of the signs.

Let \(d_\tau\) be the degree of \(\pi_\tau\) with the orientations of Section~\ref{sec:equations}, and fix a one-vertex triangulation \(\tau_*\) with simplicial lift. For each \(c\in\T(S)\) we prove
\begin{equation}\label{eq:roadmap}
       \#\pi_\tau^{-1}(c)=|d_\tau|=|d_{\tau_*}|=1 .
\end{equation}

\emph{The first equality.}
We allow the points of tangency to move independently. A Hermitian form on these motions and the projective variation has two diagonal blocks. Integration over ideal triangles and strips makes the projective block positive definite. The contact block is negative definite. These signs imply local invertibility, and the signature determines the local degree even on distinct components (Theorem~\ref{thm:local}).

Write \(K\) for the negative of the contact block. Sending a lifted contact to infinity gives a rectangle whose area and sides determine one row of \(K\). Deleting a contact changes the lifted matrix by a sum of squares, each involving at most four points. This bound yields absolute summability over a fundamental domain by mass transport. If the quadratic form of \(K\) vanishes on a velocity vector, the squares force the motions on adjacent rectangles to agree with one infinitesimal \M{} field. It descends to a holomorphic vector field on \(S\), hence vanishes.

\emph{The second equality.}
Removing a diagonal leaves one fewer equation than variables. A perturbation away from the completions gives a compact oriented one-manifold. Its boundary compares the two degrees. Together with face insertion this proves Theorem~\ref{thm:degree}.

\emph{The last equality.}
For a one-vertex triangulation the parameter space is nonempty and connected by \cite{KMT1}. Local invertibility and properness then give a one-sheeted covering.

\section{The tangency equations and their local signs}\label{sec:equations}

We express a fibre of \(\pi_\tau\) locally as the zero set of a square system and orient the packing space so that the Jacobian sign of this system is the local degree. Write \(V\) and \(E\) for the vertex and edge sets of \(\tau\), and set
\[
     v=|V|,\qquad m=|E|,\qquad d=3g-3 .
\]
Euler's formula gives \(m=3v+2d\). Throughout, incidences are counted on lifts before passing to the quotient. In particular a loop contributes twice to the degree of its vertex.

\subsection{Markings}\label{sec:markings}
Let \(\Gamma\) be the deck group of \(X\to S\). A marking of the nerve supplies a \(\Gamma\)-equivariant labeling of the lifted disks by the vertices of the lifted triangulation. Fix one lift of each vertex of \(V\).

This convention introduces no multiplicity. Indeed, a cellular automorphism isotopic to the identity induces a simplicial automorphism after two barycentric subdivisions. Its piecewise linear realization is conformal for the conformal structure obtained by making the small triangles equilateral, with removable singularities at the vertices. It is homotopic to the original automorphism, by extending the homotopy successively over the cells. A conformal automorphism of a closed Riemann surface of genus at least two homotopic to the identity is the identity. The equivariant lift is unique since the center of \(\Gamma\) is trivial. The same argument applies to the cell decompositions in Section~\ref{sec:compact}.

Our packings satisfy the hypotheses of Bonsante and Wolf \cite[Definition~3.7]{BW}. The stabilizer of a lifted interstice preserves its compact closure, so it is finite by proper discontinuity and trivial since \(\Gamma\) is torsion-free. The open interstice therefore projects injectively to \(S\). Section~\ref{sec:orthogonal} shows that it develops bijectively onto a triangular region in \(\CP\).

For a one-vertex triangulation \(\tau_*\), let \(C_{\tau_*}\) be the space of admissible edge cross ratios \cite[Definition~2.18]{KMT1}. By \cite[Lemma~2.17]{KMT1}, each admissible assignment determines a unique marked pair, so the cross ratio map \(\calP_{\tau_*}\to C_{\tau_*}\) is bijective. It is continuous since each coordinate is computed from finitely many developed points of tangency, as in \cite[Section~8]{BW}. By \cite[Theorem~1.1]{BW} and \cite[Main Theorem~2(i)]{KMT1}, the two spaces are manifolds of the same dimension \(6g-6\). Invariance of domain makes this bijection a homeomorphism. In particular \(\calP_{\tau_*}\) is nonempty and connected.

\subsection{A square system over a conformal structure}
Fix a representative of \(c\in\T(S)\). Let \(H(c)\) be the complex vector space of holomorphic quadratic differentials on this Riemann surface. Its dimension is \(d\). The Schwarzian derivative identifies the projective structures over \(c\) with an affine space modeled on \(H(c)\) \cite{Dumas}. We take the uniformizing projective structure as origin.

A point of the configuration space \(\calM_c(V)\) consists of a projective structure over \(c\) and one closed round disk in \(X\) for each chosen vertex lift. At this stage disks may overlap. The developing map is injective on the closure of each disk \cite[Lemma~3.2]{BW}. It is then injective in a neighborhood of that closure, by compactness and local injectivity. In particular a small variation of the developed disk and of the projective structure lifts uniquely near the given disk. This gives local coordinates on \(\calM_c(V)\), including when different inverse branches give the same developed disk.

To distinguish the branches, normalize \(\dev\) smoothly over a coordinate neighborhood of projective structures. Record each disk by its angular radius \(r\) and the point \(x\in X\) in the disk over its spherical center \(w\). Then \(w=\dev(x)\), and the inverse branch is determined by its value \(x\) at \(w\). By the preceding paragraph the admissible data form an open subset of the product of this neighborhood with \((X\times(0,\pi))^v\). These models give a Hausdorff, second countable configuration space.

The parameter space of round disks on the sphere is \(\mathbb S^2\times(0,\pi)\), by spherical center and angular radius. We orient each disk factor in these coordinates and \(H(c)\) by its complex orientation. An ordering of \(V\) orients \(\calM_c(V)\), a real manifold of dimension \(2d+3v=m\). A change of developing map or vertex lift preserves this orientation. The coordinate change is block triangular, and the \M{} group is connected.

For \(e\in E\), choose a lift and translate the selected disks to its endpoints. If the developed disks have centers \(w_1,w_2\) and radii \(r_1,r_2\), set
\begin{equation}\label{eq:gap}
 F_e=\frac{\cos r_1\cos r_2-w_1\cdot w_2}{\sin r_1\sin r_2}-1 .
\end{equation}
This is the inversive distance minus one. Indeed, in \(\R^{3,1}\) with negative last coordinate, the vectors \((w_i,\cos r_i)/\sin r_i\) are the unit spacelike normals of the disks, and \(F_e\) is minus their Lorentz product minus one. Hence \(F_e\) is independent of the chosen lift.

Near an external tangency, \(F_e=0\) expresses tangency and \(F_e>0\) gives separation. Indeed, a single chart contains a neighborhood of the contact, and outside it the two closed lifts are separated. Only finitely many translates can meet the chosen compact lifts under small variations. On the common zero set no new contacts occur, and cyclic orders and the marking persist. The lifted faces retain their simple triangular boundaries, so Lemma~\ref{lem:triangularface} applies to the full tangency graph. Near a packing the fibre of \(\pi_\tau\) is the zero set of
\[
          F_\tau=(F_e)_{e\in E}:\calM_c(V)\longrightarrow\R^E .
\]

When \(c\) varies, write \(\calM(V)\) for the total space with fibres \(\calM_c(V)\) over \(\T(S)\). Let \(\widehat F_\tau:\calM(V)\to\R^E\) be the map given by \eqref{eq:gap} on each fibre. Thus \(F_\tau\) is its restriction to the fibre over the specified \(c\).

\begin{lemma}\label{lem:regular}
At a packing \(x\) over \(c\), the differential \(\dd\widehat F_\tau\) is surjective. Restriction to the fibre gives a canonical identification
\[
               \ker(\dd F_\tau)_x\simeq\ker(\dd\pi_\tau)_x .
\]
Projection of this kernel to the projective variation in \(H(c)\) is injective.
\end{lemma}

\begin{proof}
Bonsante and Wolf \cite[Sections~4 and~6]{BW} prove that the full tangency system has rank \(m\) at every packing. Their equations use the Lorentz products in \eqref{eq:gap} with the opposite sign convention. Their variables are the holonomy and the equivariant disk normals, modulo simultaneous conjugacy. By the theorem of Hejhal, Earle and Hubbard \cite[Theorem~5.1]{Dumas}, the holonomy map on projective structures is a local diffeomorphism. The inverse branches used to lift the disks contribute no infinitesimal parameters. Hence \(\dd\widehat F_\tau\) has rank \(m\) and
\[
 T_x\calP_\tau=\ker(\dd\widehat F_\tau)_x,\qquad
 \ker(\dd\pi_\tau)_x=T_x\calP_\tau\cap T_x\calM_c(V).
\]
The intersection is precisely \(\ker(\dd F_\tau)_x\). A vector in it with zero projective variation has zero holonomy variation and hence vanishes by \cite[Theorem~7.1]{BW}. In Theorem~\ref{thm:local} we will also rule out nonzero projective variations in this kernel.
\end{proof}

\subsection{The local sign and the degree}
Fix orderings of \(V\) and \(E\). At a regular value \(c\) of \(\pi_\tau\), put
\begin{equation}\label{eq:count}
 d_\tau(c)=
 \sum_{x\in\pi_\tau^{-1}(c)}\sgn\det(\dd F_\tau)_x .
\end{equation}
By Lemma~\ref{lem:regular} the determinant is nonzero at every point of the fibre. The fibre is finite by properness, proved in Proposition~\ref{prop:compact} independently of any degree calculation. Reordering either set multiplies all signs by the same factor.

Orient \(\calM(V)\) by placing the orientation of \(\calM_c(V)\) before the complex orientation of \(\T(S)\). Local representatives of the marked conformal structures may be chosen smoothly. On an overlap the identification is by a marked conformal isomorphism. Its action on quadratic differentials is complex linear, and in developing coordinates its action on the disk variables preserves orientation. The orientations therefore agree.

By Lemma~\ref{lem:regular}, \(\dd\widehat F_\tau\) is surjective along the packing locus. Orient that locus by requiring lifts of the ordered basis of \(\R^E\), followed by a positive basis of \(T_x\calP_\tau\), to form a positive basis of \(T_x\calM(V)\). At a regular point the lifts can be taken in \(T_x\calM_c(V)\). Relative to the vertical and base coordinates, the resulting matrix is block upper triangular with diagonal blocks \((\dd F_\tau)_x^{-1}\) and \((\dd\pi_\tau)_x\). Its positive determinant gives
\[
       \sgn\det(\dd\pi_\tau)_x=\sgn\det(\dd F_\tau)_x .
\]
Thus \eqref{eq:count} computes the degree of the proper map \(\pi_\tau\). Since \(\T(S)\) is connected, we can write \(d_\tau\) for its common value.

\subsection{Reduction of the main theorem}
We first compare the signs on different components for a fixed nerve.

\begin{theorem}\label{thm:local}
The map \(\pi_\tau\) is a local diffeomorphism. For fixed orderings of \(V\) and \(E\), the sign of \(\det\dd F_\tau\) is the same at every marked packing with nerve \(\tau\).
\end{theorem}

The absolute degree allows comparison across different nerves.

\begin{theorem}\label{thm:degree}
Let \(\tau,\tau'\) be triangulations of \(S\) with simplicial universal lifts. Then
\[
                       |d_\tau|=|d_{\tau'}|.
\]
\end{theorem}

\begin{proof}[Proof of Theorem~\ref{thm:main}]
We use Theorems~\ref{thm:local} and~\ref{thm:degree} together with properness from Proposition~\ref{prop:compact}. First choose a one-vertex triangulation \(\tau_*\). For instance, triangulate a standard hyperbolic fundamental \(4g\)-gon with all corners identified by a fan of geodesic diagonals. Its translates form a simplicial triangulation of the hyperbolic plane by uniqueness of geodesic segments.

The space \(\calP_{\tau_*}\) is nonempty and connected by the cross ratio identification in Section~\ref{sec:markings}. Its projection is open by Theorem~\ref{thm:local} and closed by properness, hence surjective. A proper local diffeomorphism onto its target is a covering. Since \(\T(S)\) is simply connected, this connected covering has one sheet. Thus \(|d_{\tau_*}|=1\).

Finally, fix any \(c\in\T(S)\). By Theorem~\ref{thm:local} every point of the fibre for \(\tau\) is regular and all its contributions to \eqref{eq:count} have the same sign. Theorem~\ref{thm:degree} gives the middle equality in
\[
             \#\pi_\tau^{-1}(c)=|d_\tau|=|d_{\tau_*}|=1 .
\]
This proves \eqref{eq:roadmap} for every \(c\). A bijective local diffeomorphism is a diffeomorphism.
\end{proof}

Sections~\ref{sec:shear}--\ref{sec:orientation} prove Theorem~\ref{thm:local}. Sections~\ref{sec:compact} and~\ref{sec:degree} give an independent proof of Theorem~\ref{thm:degree} by comparing regular fibres.

\section{Edge coordinates at the points of tangency}\label{sec:shear}

Fix a packing over \(c\). The vertices of its nerve \(\tau\) label disks. We shall use a second triangulation \(\sigma\) whose vertices are their points of tangency. We allow these points to move independently and record the resulting changes in the angles between circumcircles. Section~\ref{sec:orientation} will relate the linearized angle equations to \(\dd F_\tau\).

\subsection{The orthogonal disks}\label{sec:orthogonal}
Call a point of tangency a \emph{contact} and let \(P\) be the set of contacts on \(S\), so \(|P|=m\). Each closed lifted disk is embedded, and two distinct lifted packing disks meet in at most one point \cite[Lemma~3.2]{BW}. At most two can pass through a given point, since their interiors are disjoint and their tangent cones there are half-planes.

For any locally finite, deck-invariant family \(\mathscr B\) of round disks in \(X\) with disjoint interiors, define its \emph{tangency graph} \(G_{\mathscr B}\) as follows. Parametrize each closed disk by the closed unit disk, choosing the parametrizations equivariantly. The image of the center is a vertex, even if the disk has no contacts. At each contact the two radii ending there form one edge. We include every contact. The following lemma recovers an interstice from a face of this graph.

\begin{lemma}\label{lem:triangularface}
For a family \(\mathscr B\) as above, let \(F\) be a relatively compact component of \(X\setminus G_{\mathscr B}\). Suppose that its entire boundary in \(X\) is a simple cycle of three edges of \(G_{\mathscr B}\). Then
\[
                    F\setminus\bigcup_{D\in\mathscr B}\overline D
\]
is a single interstice. Its closure is a topological disk bounded by one arc of each of the three incident circles.
\end{lemma}

\begin{proof}
The graph is embedded and locally finite. Put \(J=\partial_X F\). Since \(F\) is open and closed in \(X\setminus J\) and relatively compact, it is the bounded component of the complement of \(J\) in the plane \(X\). Thus \(\overline F\) is a closed disk by the Jordan--Schoenflies theorem.

Write \(v_1,v_2,v_3\) for the successive vertices of \(J\) and \(p_i\) for the contact on \(v_i v_{i+1}\), with indices modulo three. At \(v_i\) the radii to \(p_{i-1}\) and \(p_i\) are consecutive on the side of \(F\). The open sector between them lies in \(F\), since it meets \(F\) and is disjoint from the graph. Conversely, if \(x\in F\cap D\) for some \(D\in\mathscr B\), the radius from \(x\) to the center of \(D\) avoids the graph until it reaches the center. The center therefore lies on \(J\), so \(x\) belongs to one of these three sectors. Every point of \(F\cap\partial D\) is a limit of points of \(F\cap D\).

Let \(A_i\) be the closed circular arc of the sector at \(v_i\). Its relative interior contains no contact, since such a contact would give an intervening radius. Thus the open arcs lie in \(F\) and are pairwise disjoint. Cut off the sector at \(v_i\) by replacing the boundary path \(p_{i-1}v_i p_i\) with \(A_i\), successively for \(i=1,2,3\). At each step the arc joins two distinct boundary points and otherwise lies in the interior, so the Jordan--Schoenflies theorem leaves a closed disk. All three contacts remain on its boundary, and the unused open arcs remain in its interior since they miss the removed sector and its bounding arc.

The final disk is bounded by \(A_1,A_2,A_3\). Its interior is exactly \(F\setminus\bigcup_{D\in\mathscr B}\overline D\). Since \(J\) lies in the union of the closed disks, this interior is a component of their complement in \(X\).
\end{proof}

We now identify the projective structure of a triangular interstice \(I\). Its closure is a closed disk, by the packing hypothesis or by Lemma~\ref{lem:triangularface}. The developed disks lie on opposite sides of their common tangent at each contact. If their boundary circles coincided, the two inverse branches would agree along the whole circle by continuation from the contact. The two closed disks would then form a sphere in the plane \(X\), which is impossible. Thus the developed circles are pairwise externally tangent. Each pair of contacts lies on a common embedded closed disk, so their three developed images are distinct. The boundary arcs thus map homeomorphically onto a Jordan curve.

At a smooth boundary point a local projective chart maps \(I\) to the side exterior to the incident disk. At a cusp send the contact to infinity. The two incident circles become parallel lines. Near that end of the strip the part between the lines is exactly the local image of \(I\), since the two open half-planes belong to the packing disks. Thus the local sides along the smooth arcs agree across each cusp and select a single Jordan domain along the entire boundary. Glue the other closed Jordan domain to \(\overline I\) along the boundary map. The preceding local descriptions show that the extended map is a local homeomorphism also at the three cusps. It is a covering of the sphere by a sphere, hence a homeomorphism. This identifies \(I\) with the triangular region between its three developed disks.

Adjoin the disk through the three contacts on the side of each interstice. This gives the orthogonal family of \cite[Remark~2.1]{SY}. Indeed, sending a contact to infinity takes the two tangent disks to parallel half-planes. The third disk lies between them, tangent to both. The line through the two finite contacts is perpendicular to the bounding lines. Together with infinity it bounds the dual disk. Its portion outside the interstice consists of one circular segment in each of the three packing disks. This description constructs the lifted dual disk across the three arcs.

Let \(\calD\) consist of the lifted packing disks and the lifted dual disks. In each \(D\in\calD\) join consecutive contacts by geodesics of its complete hyperbolic metric, forming an ideal polygon \(F_D\). By orthogonality each side of \(F_D\) lies on a boundary circle of the other family. The circular segments cut off by distinct sides have disjoint interiors. Thus the disks cover the complement of the lifted contacts, with no triple intersections. The polygons \(F_D\) and the overlaps \(L\) of incident disks partition the cover up to their boundaries. Write \(\calS\) for the set of overlaps. In sums on \(S\) we take one representative of each deck orbit in \(\calD\) or \(\calS\).

Each overlap \(L\) has two boundary arcs, one on each of the adjacent ideal polygons. We call these arcs the \emph{seams} of \(L\). Send the two endpoints of \(L\) to \(0,\infty\) in a projective coordinate \(Z\). The overlap becomes a sector of angle \(\pi/2\). In the coordinate \(s=\log Z=x+\ii y\) it is a strip
\[
              -\infty<x<\infty,\qquad \alpha<y<\alpha+\pi/2 .
\]

\subsection{The rectangle at a contact}
At a lift of \(p\in P\) choose one incident interstice. There is a unique projective coordinate \(z\) taking \(p\) to infinity, the two packing disks \(D_L,D_R\) to \(\re z<0,\ \re z>1\), respectively, and the dual disk \(T\) of the chosen interstice to \(\im z<0\). This convention determines the order \(L,R\). The opposite dual disk \(T'\) is \(\im z>h_p\), where \(h_p>0\) by the order of the contacts on either packing circle. The distance \(h_p\) between the two dual half-planes is the edge cross ratio of \cite[Section~8, Figure~9]{BW}, independent of which interstice is chosen first. Let \(D_p\) be the closed rectangle with vertices
\[
                     0,\quad 1,\quad 1+\ii h_p,\quad \ii h_p
\]
in counterclockwise order. These are the other endpoints of the four strips incident to \(p\). Exchanging \(T,T'\) replaces \(z\) by \(1+\ii h_p-z\), so the coefficient of a tangent vector at \(p\) in the local coordinate \(1/z\) changes sign.

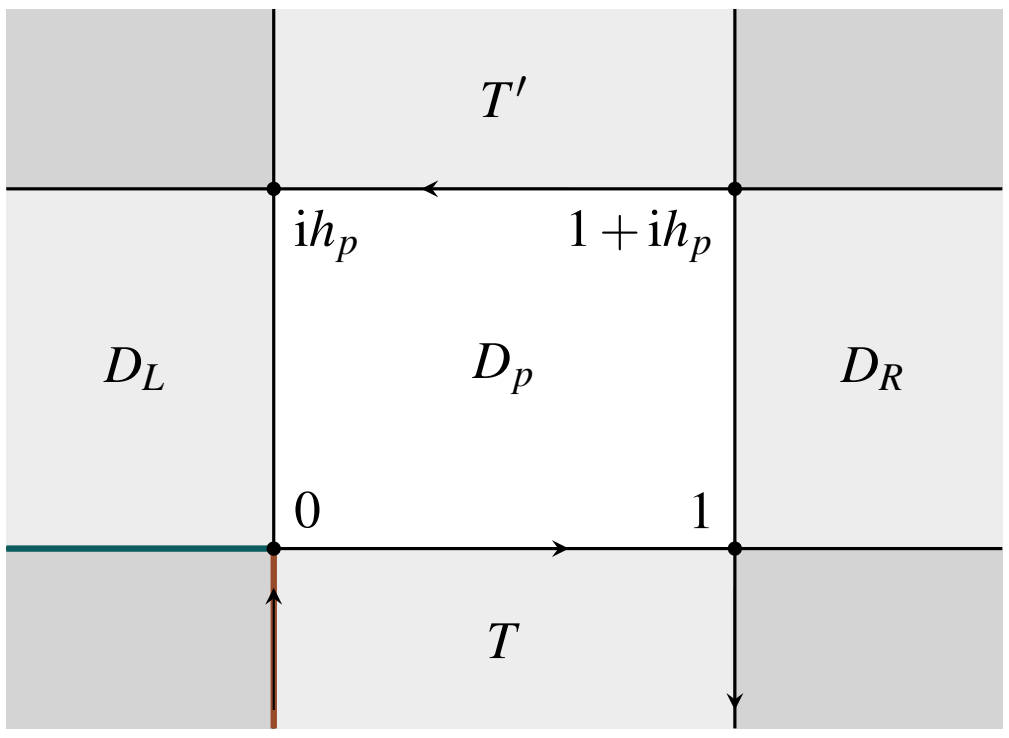
\begin{figure}[htb]
\centering
\begin{tikzpicture}[x=3.05cm,y=3.05cm,font=\small,line join=round]
\def\hh{0.78}
\fill[black!7] (-.58,-.39) rectangle (0,1.17);
\fill[black!7] (1,-.39) rectangle (1.58,1.17);
\fill[black!7] (0,-.39) rectangle (1,0);
\fill[black!7] (0,\hh) rectangle (1,1.17);
\foreach \xa/\xb in {-.58/0,1/1.58}{
  \fill[black!17] (\xa,-.39) rectangle (\xb,0);
  \fill[black!17] (\xa,\hh) rectangle (\xb,1.17);}
\draw[semithick] (-.58,0)--(1.58,0) (-.58,\hh)--(1.58,\hh)
 (0,-.39)--(0,1.17) (1,-.39)--(1,1.17);
\draw[teal,very thick] (-.58,0)--(0,0);
\draw[copper,very thick] (0,-.39)--(0,0);
\foreach \pt in {(0,0),(1,0),(1,\hh),(0,\hh)}\fill \pt circle (1.35pt);
\node[above right] at (0,0) {\(0\)};
\node[above left] at (1,0) {\(1\)};
\node[below left] at (1,\hh) {\(1+\ii h_p\)};
\node[below right] at (0,\hh) {\(\ii h_p\)};
\node at (.5,-.20) {\(T\)};
\node at (.5,.98) {\(T'\)};
\node at (-.30,.39) {\(D_L\)};
\node at (1.30,.39) {\(D_R\)};
\draw[->,>=stealth] (0,-.35)--(0,-.085);
\draw[->,>=stealth] (1,-.085)--(1,-.35);
\draw[->,>=stealth] (.32,0)--(.64,0);
\draw[->,>=stealth] (.64,\hh)--(.32,\hh);
\node at (.5,.39) {\(D_p\)};
\end{tikzpicture}
\caption{The chart at \(p=\infty\). The vertical arrows orient the packing circles and the horizontal arrows orient \(\partial D_p\). In the lower left overlap the horizontal seam borders \(F_{D_L}\) and the vertical seam borders \(F_T\). Both belong to the same strip.}
\label{fig:rectangle}
\end{figure}

\subsection{The skew form}
The arcs between consecutive contacts on each packing circle bound the packing polygons and the interstices. Each such \emph{strip edge} represents one edge of \(\sigma\) but corresponds to two seams of a single strip (Figure~\ref{fig:rectangle}).

In each packing polygon, choose one corner and draw all diagonals from it. We call these the \emph{fan diagonals} and keep the choices fixed. The resulting triangulation \(\sigma\) has vertex set \(P\) and edge set \(J\). The sum of the numbers of sides of the packing polygons is \(2m\). Thus there are \(2m\) strip edges and \(2m-3v=m+2d\) fan diagonals. Putting \(n=m+d\), we obtain
\[
                    |J|=3m+2d,\qquad |J|-|P|=2n .
\]

For an oriented lifted edge \(ij\) of \(\sigma\), write \(ijk\) for the triangle on the left and \(jil\) for that on the right. Define \(B:\R^J\to\R^J\) by
\begin{equation}\label{eq:skew}
                (B\lambda)_{ij}=\lambda_{ik}-\lambda_{il}
                                   +\lambda_{jl}-\lambda_{jk}.
\end{equation}
Edge entries are independent of orientation. The three contributions of each triangle form a skew-symmetric matrix. Up to sign and scale this is the skew form in Penner's formula for decorated length coordinates \cite{Penner}. Lam \cite[Theorem~1.3]{Lam} relates this form to the Goldman form for circle patterns. We use \eqref{eq:skew} to fix the normalization throughout.

\begin{lemma}\label{lem:quotient}
The kernel of \(B\) consists of the lists \(\lambda_{ij}=t_i+t_j\), with \(t\in\R^P\). Its image consists of the lists whose entries sum to zero at each vertex, counting a loop twice. Consequently
\[
 W=\R^J/\ker B,\qquad
 \Omega(\lambda,\mu)=\lambda^{\mathsf T}B\mu
\]
is a symplectic vector space of dimension \(2n\).
\end{lemma}

\begin{proof}
In \(ijk\) prescribe \(2t_i=\lambda_{ij}+\lambda_{ik}-\lambda_{jk}\). The prescriptions on the two sides of \(ij\) agree precisely when \((B\lambda)_{ij}=0\). The triangles around \(i\) form a cycle, so this defines \(t_i\) on the kernel. The three corner equations recover \(\lambda_{ij}=t_i+t_j\), and the converse follows by substitution. This expression determines \(t\) uniquely. Skew symmetry identifies the image with the orthogonal complement of the kernel for the ordinary dot product, giving the stated vertex conditions and dimension.
\end{proof}

\subsection{The differential of the edge coordinates}
The variables for the angle equations form the complex vector space
\[
       \calU=H(c)\oplus\bigoplus_{p\in P}T_p^{1,0}S .
\]
An element \((q,a)\in\calU\) is an infinitesimal variation of the projective structure over \(c\), together with a velocity for each marked point on the fixed surface. In a varying projective chart \(z_t\) let \(\mathcal V=\dot z_t|_{t=0}\circ z_0^{-1}\) and \(z=z_0\). Write \(q=q_z\,\dd z^2\). The infinitesimal Schwarzian equation is \(\mathcal V'''(z)=q_z\). A change of chart pushes \(\mathcal V\) forward by the initial \M{} transformation and adds an infinitesimal \M{} field, a polynomial of degree at most two. In a logarithmic coordinate \(s=\log Z\) put \(w(s)=\mathcal V(Z)/Z\) and \(q=Q(s)\,\dd s^2\). Differentiating gives
\begin{equation}\label{eq:Q}
                  Q=w'''-w',\qquad Q=O(e^{-2|x|}).
\end{equation}
The estimate on a strip is uniform up to its sides, by regularity of \(q\) at \(0,\infty\).

Let \(z_i\) be the developed position of a lift of a marked point. Its velocity includes both the chart variation and the prescribed point motion. Choose a nonzero tangent frame at each marked point and continue it to first order. If \(f_i\) is its developed coefficient, set \(\xi_i=\dot f_i/f_i\). Use a chart in which both endpoints of the edge in question are finite, and put
\begin{equation}\label{eq:lambda}
           \lambda_{ij}=\frac{\dot z_i-\dot z_j}{z_i-z_j}
                                   -\tfrac12(\xi_i+\xi_j).
\end{equation}
The endpoints are distinct in the development of the incident disk. Formula~\eqref{eq:lambda} is half the logarithmic derivative of \((z_i-z_j)^2/(f_if_j)\), an invariant of moving \M{} transformations. Frame changes add an element of \((\ker B)_\C\). We obtain a complex linear map
\[
    \Lambda:\calU\longrightarrow W_\C=W\otimes_\R\C,\qquad
                    (q,a)\longmapsto[\lambda] .
\]
Indeed one may take constant frames in fixed local conformal coordinates and solve \(\mathcal V'''=q_z\) with zero initial two-jet. The ambiguity in \(\mathcal V\) is precisely the infinitesimal \M{} action.

Write \(x_{ij}=(B\lambda)_{ij}\). In a moving coordinate \(Z\) keeping \(i,j\) at \(0,\infty\), respectively, \eqref{eq:skew} becomes
\begin{equation}\label{eq:angle}
             x_{ij}=\frac{\dot Z_k}{Z_k}-\frac{\dot Z_l}{Z_l}.
\end{equation}
Thus \(\im x_{ij}\) is the variation of the angle at \(i\) from the right circumcircle to the left, taken locally modulo \(\pi\). The real linear map
\begin{equation}\label{eq:Y}
        Y:\calU_\R\longrightarrow\Image B,\qquad Y=\im(B\Lambda)
\end{equation}
has domain and range of the same real dimension \(2n\). Here \(\calU_\R\) is the underlying real vector space. The condition \(Yu=0\) means that all these angles are stationary to first order.

\subsection{Isotropy}
We extend \(\Omega\) complex bilinearly. The next identity will relate the real determinant of \(Y\) to the signature of a Hermitian form.

\begin{lemma}\label{lem:isotropic}
For all \(u,u'\in\calU\), one has \(\Omega(\Lambda u,\Lambda u')=0\).
\end{lemma}

\begin{proof}
By bilinearity, it suffices to treat variations of the points alone and variations of the projective structure alone.

\smallskip
\noindent\emph{One variation moves only the points.}
At a contact \(p\) use the coordinate of Figure~\ref{fig:rectangle}, with \(p=\infty\). The contribution of this endpoint to \(\lambda_{pj}\) is \(-a_pz_j\), where \(a_p\) is the velocity in \(1/z\). To include \(z_j=0\), compute in \(1/(z+b)\) with \(b\ne-z_j\), keeping the frame at \(p\) constant in \(1/z\). In \eqref{eq:lambda} the contribution is \(-a_p(z_j+b)+ba_p\).

For the other variation normalize the chart to keep \(p\) at infinity. Order the neighbors so that the third vertex on the left of \(pj\) is \(j-1\). Taking \(Z=1/(z-z_j)\) in \eqref{eq:angle} gives
\[
     x_{pj}=s_j-s_{j-1},\qquad
     s_j=\frac{\dot z_{j+1}-\dot z_j}{z_{j+1}-z_j}.
\]
Consequently
\[
     \sum_j z_jx_{pj}=-\sum_j(z_{j+1}-z_j)s_j
                     =-\sum_j(\dot z_{j+1}-\dot z_j)=0 .
\]
The sum is over the developed star of a single lift. Summing the endpoint contributions gives the assertion, even when the two endpoints of an edge have the same label on \(S\).

\smallskip
\noindent\emph{Both variations fix the points on \(S\).} Realize the triangles inside their ideal polygons, leaving the strips in place. For the first variation use a separate \M{} normalization in each triangle \(A\) that fixes its three developed vertices. The normalized field \(\mathcal V_A\) vanishes at all three. Fix a lift of the oriented edge \(ij\) and compare the two adjacent fields in the same initial developing coordinate \(Z\). Set \(w_A=\mathcal V_A(Z)/Z\) in the logarithmic coordinate. If \(A,A'\) lie on the left and right, the two normalizations subtract the two respective logarithmic velocities in \eqref{eq:angle}, so
\begin{equation}\label{eq:jump}
                        w_A-w_{A'}=-x_{ij}.
\end{equation}
A fan diagonal is a common side of two ideal triangles. At a strip edge \(ij\), the triangles \(A,A'\) border different seams of the same strip. Continue \(\mathcal V_A\) across the strip in the chart of the disk containing \(A\). The two traces then agree on the seam next to \(A\), and the jump \eqref{eq:jump} occurs only on the seam next to \(A'\). Orient that seam from \(i\) to \(j\), with the continued field on its left.

The integral along the oriented side carrying the jump is
\begin{equation}\label{eq:primitive}
  \int_i^j Q\,\dd s=[w_A''-w_A]_{-\infty}^{+\infty}
     = \mathcal V_A'(i)+\mathcal V_A'(j)=-2\lambda_{ij}.
\end{equation}
Indeed \(w_A\) tends to \(\mathcal V_A'(i)\) and \(-\mathcal V_A'(j)\) at its two ends, with \(w_A',w_A''=O(e^{-|x|})\). The derivatives at the endpoints are taken in regular coordinates. With frames stationary on \(S\), their developed logarithmic derivatives in the normalized chart are exactly \(\mathcal V_A'(i)\) and \(\mathcal V_A'(j)\), proving the last equality.

Form the analogous fields \(\widetilde{\mathcal V}_A\) for the second variation. Changing the lift of a triangle and transporting the field back by the initial holonomy changes a normalized field by an infinitesimal \M{} field. This difference vanishes at the three distinct developed vertices, hence is zero. We may therefore pair the boundary integrals on any common lift of a side.

Integrate the holomorphic one-form \(q\,\widetilde{\mathcal V}_A\) around the oriented boundaries of the pieces. In a regular coordinate at each endpoint, \(q\,\widetilde{\mathcal V}_A\) is bounded and the truncating arcs have length tending to zero. Pairing the jump \eqref{eq:jump} of the second variation with the integral \eqref{eq:primitive} of the first gives
\[
         0=\sum_{ij\in J}(-x'_{ij})(-2\lambda_{ij})
           =2\Omega(\Lambda u,\Lambda u').
\]
This proves the remaining case.
\end{proof}

\section{A Hermitian form on infinitesimal variations}\label{sec:blocks}

We first relate the kernel of \(Y\) to the two estimates needed for local rigidity. The skew form of Section~\ref{sec:shear} defines a Hermitian form on \(\calU\), conjugate linear in its first argument,
\begin{equation}\label{eq:hform}
        \calH(u,u')=\frac{1}{2\ii}\,
                    \Omega(\overline{\Lambda u},\Lambda u').
\end{equation}
If \(\lambda\) represents \(\Lambda u\) and \(x=B\lambda\), then
\(\calH(u,u)=(\re\lambda)^{\mathsf T}\im x\).
Choose a complex basis of \(H(c)\) and the reciprocal coordinate \(1/z\) of Figure~\ref{fig:rectangle} at each contact. Write
\begin{equation}\label{eq:blocks}
       [\calH]=\begin{pmatrix}A&C\\ C^*&-K\end{pmatrix},
\end{equation}
where the star denotes conjugate transpose. The blocks \(A\) and \(-K\) correspond to the projective variation \(q\) and the contact velocities \(a\), respectively.

\subsection{The two estimates needed for rigidity}
Set \(Y_0=\im\Lambda:\calU_\R\to W\). By Lemma~\ref{lem:quotient}, \(B\) induces an isomorphism \(W\to\Image B\), which we also denote by \(B\). Thus \(Y=BY_0\). The following identity explains why a Hermitian form controls the real angle equations.

\begin{lemma}\label{lem:pull}
As real alternating forms on \(\calU_\R\),
\begin{equation}\label{eq:realpull}
                       Y_0^*\Omega=-\im\calH .
\end{equation}
In particular, \(\ker Y\subseteq\ker\calH\), and \(Y\) is invertible if and only if \(\calH\) is nonsingular.
\end{lemma}

\begin{proof}
Write \(\Lambda u=r+\ii s\) and \(\Lambda u'=r'+\ii s'\) with \(r,s,r',s'\in W\). Taking real parts in Lemma~\ref{lem:isotropic} gives \(\Omega(r,r')=\Omega(s,s')\). Hence \eqref{eq:hform} gives
\[
 -\im\calH(u,u')=\tfrac12\bigl(\Omega(r,r')+\Omega(s,s')\bigr)
                 =\Omega(Y_0u,Y_0u').
\]
The real kernel of \(\im\calH\) equals the kernel of \(\calH\), since testing against \(\ii u'\) also detects the real part. This proves the inclusion. The spaces \(\calU_\R\) and \(W\) have the same dimension and \(\Omega\) is nondegenerate. Thus \(Y_0^*\Omega\) is nondegenerate precisely when \(Y_0\) is invertible.
\end{proof}

If \(Y(q,a)=0\), Lemma~\ref{lem:pull} and \eqref{eq:blocks} give
\[
                     Aq+Ca=0,\qquad C^*q-Ka=0 .
\]
Multiply the two equations by \(q^*\) and \(a^*\), respectively. Subtracting the conjugate of the second scalar equation from the first cancels \(q^*Ca\) and gives
\begin{equation}\label{eq:cancel}
                        q^*Aq+a^*Ka=0 .
\end{equation}
We shall prove \(A>0\) and \(K>0\). Then \eqref{eq:cancel} forces \(q=a=0\). Section~\ref{sec:orientation} identifies the resulting kernel with \(\ker\dd F_\tau\) and compares orientations. The proof below treats \(A\) and derives a row formula for \(K\). Sections~\ref{sec:deletion} and~\ref{sec:random} use that formula to prove strict positivity on the surface. The remark after the proof of Theorem~\ref{thm:local} explains why \(K\ge0\) suffices if one invokes the holonomy immersion theorem.

\subsection{Variations of the projective structure}
Fix \(q\in H(c)\) and keep all contacts stationary on \(S\). We seek a piecewise smooth vector field \(\Psi\) for which the boundary integral of \(q\Psi\) recovers \(q^*Aq\) after division by \(2\ii\) and passage to the real part. By \eqref{eq:primitive}, the integral of \(Q\,\dd s\) along the oriented side of \(ij\) is \(-2\lambda_{ij}\). The required jump of the coefficient of \(\Psi\) in logarithmic coordinates is therefore \(-\ii\im x_{ij}\), since
\[
 \re\left(\frac{1}{2\ii}(-\ii\im x_{ij})(-2\lambda_{ij})\right)
                =\re\lambda_{ij}\,\im x_{ij}.
\]
Where the normalization is unchanged, the two traces must agree.

Use the normalized fields of Lemma~\ref{lem:isotropic}. On each triangle take an upper half-plane coordinate \(z=u+\ii\eta\) on its circumdisk. For the normalized variation \(\mathcal V\) set
\begin{equation}\label{eq:faceP}
 \Psi^z=\tfrac12\bigl(\mathcal V-\overline{\mathcal V}-(z-\bar z)\overline{\mathcal V'}
                  -\tfrac12(z-\bar z)^2\overline{\mathcal V''}\bigr).
\end{equation}
On a strip use the field continued from the triangle on the left of the oriented edge. Set
\begin{equation}\label{eq:stripP}
 \Psi^s=\overline{w''}-\tfrac12\overline w+\tfrac12w .
\end{equation}

\begin{lemma}\label{lem:P}
The two formulas give the same trace along a seam if one uses the same normalized variation on both sides. They define bounded fields in regular endpoint coordinates. On their respective pieces,
\[
 \partial_{\bar z}\Psi^z=\eta^2\overline{q_z},\qquad
 \partial_{\bar s}\Psi^s=\overline Q+\tfrac12\overline{w'} .
\]
\end{lemma}

\begin{proof}
At any point of a disk, take the unique infinitesimal \M{} field having the same two-jet as \(\mathcal V\). Reflect this polynomial vector field in the boundary circle, and evaluate the reflected field at the original point. Half the difference between \(\mathcal V\) and this value gives \eqref{eq:faceP}. In the upper half-plane the reflected polynomial has conjugate coefficients, which gives the displayed Taylor formula. Matching two-jets and reflection are natural under \M{} coordinate changes. In particular the formula is independent of the initial choice of half-plane coordinate.

On a seam rotate \(Z\) so that the seam is the positive real ray. The disk whose polygon has this seam has imaginary axis as boundary. Reflection in that boundary acts by \(s\mapsto\bar s+\ii\pi\) modulo \(2\pi\ii\). At a real point \(s_0\), the osculating infinitesimal \M{} field in the logarithmic coordinate has the form
\[
 A e^{s-s_0}+B+C e^{-(s-s_0)} .
\]
Here \(A+C=w''(s_0)\) and \(B=w(s_0)-w''(s_0)\). The reflected value at \(s_0\) is \(-\bar A+\bar B-\bar C=\overline{w(s_0)}-2\overline{w''(s_0)}\). This gives \eqref{eq:stripP}. The computation on the other seam uses the other disk. Interchanging endpoints changes \(s\) to \(-s+\mathrm{const}\) and transforms the coefficient by the vector field rule.

On a triangle the formula in a regular coordinate is bounded up to each endpoint. On the strip \(w\) tends to a constant at either end, with \(w',w''=O(e^{-|x|})\) by the stationary endpoint normalization. The coefficient in a regular coordinate thus tends to zero. The derivative identities follow by differentiation. In the first formula the terms involving \(\overline{\mathcal V'}\) and \(\overline{\mathcal V''}\) cancel, leaving \(-\tfrac14(z-\bar z)^2\overline{\mathcal V'''}\).
\end{proof}

\begin{lemma}\label{lem:strip}
On a strip with both endpoints stationary in the normalized chart one has
\[
 \re\int_L Q\,\partial_{\bar s}\Psi^s\,\dd x\,\dd y
 \ \ge\ \tfrac12\int_L |Q|^2\,\dd x\,\dd y.
\]
\end{lemma}

\begin{proof}
Fix \(y\), put \(r=w'\), and take \(L^2\)-norms in \(x\). By \eqref{eq:Q} and Lemma~\ref{lem:P},
\[
       Q=r_{xx}-r,\qquad
       2\partial_{\bar s}\Psi^s=\overline Q+\overline{r_{xx}} .
\]
Since \(r,r_x=O(e^{-|x|})\) at both ends, integration by parts gives
\[
\begin{aligned}
  2\re\int_\R Q\,\partial_{\bar s}\Psi^s\,\dd x
      &=\norm{Q}_2^2+\re\int_\R(r_{xx}-r)\overline{r_{xx}}\,\dd x\\
      &=\norm{Q}_2^2+\norm{r_{xx}}_2^2+\norm{r_x}_2^2 .
\end{aligned}
\]
Dropping the last two terms and integrating in \(y\) proves the lemma.
\end{proof}

The positivity estimate follows by integrating the two local expressions against \(q\).

\begin{proposition}\label{prop:positiveblock}
In the coordinates just specified, for \(q=q_z\,\dd z^2=Q\,\dd s^2\) on the respective pieces,
\begin{equation}\label{eq:Ablock}
 q^*Aq\ \ge\
 \sum_{D\in\calD}\int_{F_D} \eta^2|q_z|^2\,\dd u\,\dd\eta
 +\tfrac12\sum_{L\in\calS}\int_L |Q|^2\,\dd x\,\dd y .
\end{equation}
In particular \(A\) is positive definite.
\end{proposition}

\begin{proof}
Integrate the form \(q\,\Psi\) around the oriented boundaries of the pieces, truncating at the contacts. In regular endpoint coordinates \(q\Psi\) is bounded by Lemma~\ref{lem:P}, and the truncating arcs have length \(O(\epsilon)\) at radius \(\epsilon\). Their integrals therefore tend to zero. The area integrand given by Stokes' theorem, after division by \(2\ii\), is \(q_z\partial_{\bar z}\Psi^z\) in a triangle and \(Q\partial_{\bar s}\Psi^s\) in a strip. By Lemmas~\ref{lem:P} and~\ref{lem:strip}, the real part of the sum of these integrals dominates the right hand side of \eqref{eq:Ablock}.

For the boundary calculation fix an oriented edge \(ij\). By \eqref{eq:jump} the change of normalization from right to left is the constant \(b=-x_{ij}\) in the \(s\)-coordinate. Along a fan diagonal the field \(bZ\) reflects to \(\bar bZ\) in the boundary line of the disk through \(0,\infty\). The left trace of \(\Psi^s\) minus its right trace is thus \((b-\bar b)/2=-\ii\im x_{ij}\). Along a strip the two traces agree on the left seam by Lemma~\ref{lem:P}. On the right seam, adding \(b\) to \(w\) in \eqref{eq:stripP} gives the same jump.

The jump is precisely the one prescribed above. By \eqref{eq:primitive} the total real boundary contribution after division by \(2\ii\) is
\[
            \sum_{ij\in J}\re\lambda_{ij}\,\im x_{ij}=q^*Aq .
\]
This proves \eqref{eq:Ablock}. If \(q^*Aq=0\), the integral over each ideal polygon vanishes, so \(q=0\) by holomorphicity.
\end{proof}

\subsection{Variations of the contacts}
Now fix the projective structure. Write \(z=z_p\) for the fixed coordinate of Figure~\ref{fig:rectangle} at \(p=\infty\). Let \(a_p\) be the velocity in \(1/z\). Denote the neighbors of \(p\) in the developed star of \(\sigma\) by \(z_j\) and their velocities in the fixed \(z\)-chart by \(\dot z_j\). Order them so that the third vertex on the left of \(pj\) is \(j-1\). This is the counterclockwise order around \(D_p\) in Figure~\ref{fig:rectangle}. Indeed, it runs through the lower interstice, the right polygon, the upper interstice and the left polygon. Diagonals of the two fans can only subdivide the vertical sides.

\begin{proposition}\label{prop:negativeblock}
Set \(\Delta_j=z_{j+1}-z_j\), using cyclic indices. The row of \(K\) at \(p\) is
\begin{equation}\label{eq:row}
 (Ka)_p=2\Area(D_p)\,a_p
       -\frac{1}{2\ii}\sum_j\frac{\overline{\Delta_j}}{\Delta_j}
                             (\dot z_{j+1}-\dot z_j).
\end{equation}
Inserting or removing a point in the interior of a straight side leaves the row unchanged.
\end{proposition}

\begin{proof}
Use \(Z=(1-t a_pz)/(z-z_j(t))\) to first order in \eqref{eq:angle}. It follows that
\[
 x_{pj}=a_p(z_{j+1}-z_{j-1})+s_j-s_{j-1},
 \qquad s_j=\frac{\dot z_{j+1}-\dot z_j}{\Delta_j}.
\]
For a test velocity \(b\) in the first slot of \eqref{eq:hform}, the contribution of its endpoint at \(p\) to \(\overline\lambda_{pj}\) is \(-\bar b_p\bar z_j\). Since \(K\) is the negative of this block, the required coefficient of \(\bar b_p\) is \((2\ii)^{-1}\sum_j\bar z_j x_{pj}\). The two identities
\[
 \sum_j\bar z_j(z_{j+1}-z_{j-1})=4\ii\Area(D_p),\qquad
 \sum_j\bar z_j(s_j-s_{j-1})=-\sum_j\overline{\Delta_j}\,s_j
\]
give \eqref{eq:row}. Consecutive parallel segments have the same ratio \(\overline{\Delta_j}/\Delta_j\), so an intermediate velocity cancels.
\end{proof}

Two features of the computation will be used below. First, for a triangulated sphere the same row formula holds with the signed area of the cyclic list of neighbors in the chart sending the central point to infinity. Only the order of the incident triangles entered the computation. Second, changing \(z\) to \(\alpha z+\beta\) divides \(a_p,b_p\) by \(\alpha\) and multiplies the row by \(\bar\alpha\). Thus its pairing with \(\bar b_p\) is independent of the affine normalization.

\section{Deletion of a lifted contact}\label{sec:deletion}

Let \(\calX\subset X\) be the full lift of \(P\). Fix the projective structure and choose the charts of Figure~\ref{fig:rectangle} equivariantly, one for each orbit of contacts. We shall replace the rectangle in \eqref{eq:row} by a convex polygon depending on which contacts remain. The remaining contacts need not come from a packing. Proposition~\ref{prop:delete} computes the change in the matrix when we delete one contact. Each term in the resulting sum of squares involves at most four velocities. This uniform bound will give the summability estimate in Section~\ref{sec:random}.

We write \(K\) for the matrix on \(P\), \(K(\calX)\) for its lifted counterpart, and \(K(U)\) for the matrix obtained by retaining the contacts in \(U\subseteq\calX\). The finite matrix \(K_{\mathrm{sph}}\) in Section~\ref{sec:sphere} describes a single deletion.

\subsection{The inverse branch at infinity}
Fix \(p\in\calX\), and let \(z_p:X\to\CP\) be the developing map in the normalization of Figure~\ref{fig:rectangle}. It is generally only locally injective. Take the inverse germ at \(\infty\) with value \(p\). Call an open Euclidean half-plane \emph{admissible at \(p\)} if this germ extends to an inverse on the half-plane, agreeing with the germ near infinity.

Let \(O_p\) be the union of all these half-planes and \(\{\infty\}\). Two intersecting open half-planes have connected unbounded intersection. Their inverse branches agree near infinity and hence on the whole intersection. They define a single inverse
\[
        f_p:O_p\longrightarrow X,\qquad z_p\circ f_p=\mathrm{id}.
\]
The set \(O_p\) contains a neighborhood of infinity, since all half-planes sufficiently far from the origin are in the domain of the original germ. Its complement \(B_p=\CP\setminus O_p\) is compact and convex in \(\C\), being an intersection of closed half-planes. It is nonempty, since there is no nonconstant holomorphic map from the sphere to \(X\), which is conformally a disk.

A point \(q\in\calX\setminus\{p\}\) is \emph{visible from \(p\)} if \(z_p(q)\in O_p\) and \(f_p(z_p(q))=q\). The second condition specifies a lift, since the developing map need not be globally injective. For \(U\subset\calX\) define
\begin{equation}\label{eq:hull}
 D_p(U)=\conv\bigl(B_p\cup
   \{z_p(q):q\in U,\ q\text{ visible from }p\}\bigr).
\end{equation}
The visible images are bounded, since \(p\) is isolated in \(\calX\), and accumulate only on \(B_p\), by local finiteness and continuity of \(f_p\). The set being convexified is therefore compact. For an open half-plane \(H\),
\begin{equation}\label{eq:empty}
 H\cap D_p(U)=\varnothing
 \quad\Longleftrightarrow\quad
 H\subset O_p\ \text{ and }\ f_p(H)\cap U=\varnothing .
\end{equation}
Indeed, the complement of \(H\) in the plane is closed and convex.

\subsection{Disks containing finitely many contacts}
To move a supporting line we must extend the inverse branch across it. The next lemma supplies the required compactness for a branch defined on a round disk in \(\CP\).

\begin{lemma}\label{lem:compactdisk}
Let \(D\subset X\) be open and suppose that the developing map sends \(D\) bijectively onto an open round disk. If \(D\cap\calX\) is finite, then \(D\) is relatively compact in \(X\).
\end{lemma}

\begin{proof}
Let \(\mathscr D\) be the lifted family of packing and dual disks in Section~\ref{sec:shear}. Its members have compact closures and cover \(X\setminus\calX\), with no triple overlap. Each open arc between consecutive contacts on the boundary of a member is contained in a unique member of the other family.

Suppose \(D\) is not relatively compact. Let \(E\in\mathscr D\) meet \(D\) and have no boundary contact in \(D\). Then \(D\cap E\) is connected, and \(D\cap\partial E\) is nonempty and lies in a single open arc between successive contacts. In fact the two inverse maps agree on the intersection of their developed disks. That intersection is connected, as is seen by sending one boundary circle to a line. Since the closure of \(E\) is embedded, agreement extends by continuity to the portion of the developed circle of \(E\) inside the image of \(D\). This portion cannot be the entire circle, since \(D\) contains none of the contacts of \(E\). It is nonempty since \(D\) meets \(E\) and cannot be contained in its compact closure.

Write \(E\to E'\) if \(D\cap\partial E\) lies on the arc contained in \(E'\). Call a member exceptional if it has a boundary contact in \(D\). There are only finitely many exceptional members. Each member has finitely many neighbors in the intersection graph of \(\mathscr D\), so only finitely many lie within graph distance two of an exceptional member. Since \(D\) is not relatively compact, it meets infinitely many members. Starting with one outside this finite set gives three successive arrows.

A return \(E\to E'\to E\) would give \(D\subset E\cup E'\), since the boundary of the union misses \(D\). Otherwise, for \(E\to E'\to E''\) we have \(D\cap\partial E'\subset E''\), which misses \(E\) because \(E,E''\) are distinct disks of the same family. The connected set \(D\cap E\) meets \(E'\) and avoids its boundary. Hence \(D\cap E\subset E'\). Applying the same argument to the next two arrows puts \(D\cap E\) in \(E''\), a contradiction.
\end{proof}

\begin{lemma}\label{lem:finite}
One has \(D_p(\calX)=D_p\). If \(\calX\setminus U\) is finite, \(D_p(U)\) is a convex polygon with \(B_p\subset\Int D_p(U)\). Its vertices are images of visible points of \(U\).
\end{lemma}

\begin{proof}
The four disks incident to \(p\) give empty open half-planes exterior to the rectangle \(D_p\). Their inverse branches extend across their closures, by compactness and \cite[Lemma~3.2]{BW}. The bounding lines can thus be shifted slightly towards the interior if contacts are permitted. It follows that \(B_p\subset\Int D_p\) and all four corners are visible. Equation~\eqref{eq:empty} gives the first assertion.

If a supporting line of \(D_p(U)\) meets \(B_p\), lift the open exterior half-plane by \(f_p\). By \eqref{eq:empty} this lift contains at most finitely many contacts, so its closure is compact by Lemma~\ref{lem:compactdisk}. The developing map is injective on the closure by \cite[Lemma~3.2]{BW}, hence in a neighborhood of it. The image of that neighborhood contains the closed half-plane together with infinity. By compactness on the sphere it contains an open half-plane whose boundary is shifted a small distance inward. This would put the original support line in \(O_p\), contradicting its intersection with \(B_p\). This excludes a lower-dimensional hull as well. The visible images accumulate only on \(B_p\), so only finitely many can lie on the boundary. Every extreme point of the convex hull of a compact set in the plane belongs to that set. The assertion follows.
\end{proof}

\subsection{The deletion formula}
Call \(U\subset\calX\) \emph{cofinite} if \(\calX\setminus U\) is finite. At each \(r\in\calX\) record the velocity \(a_r\) in the reciprocal coordinate \(1/z_r\), where \(z_r\) is the developing map normalized at \(r\). For cofinite \(U\) define a matrix \(K(U)\) indexed by \(\calX\). Set rows outside \(U\) equal to zero. At \(p\in U\) use \eqref{eq:row} for the vertices of \(D_p(U)\) in counterclockwise order, expressing their velocities in the \(z_p\)-chart. Each row has finite support.

Thus \(K\) in \eqref{eq:blocks} is a finite matrix indexed by the contacts on \(S\), whereas \(K(\calX)\) has one row for each lifted contact. For an equivariant list its output is the lift of the output of \(K\), by Lemma~\ref{lem:finite} and the cancellation of collinear subdivisions in Proposition~\ref{prop:negativeblock}.

\begin{proposition}\label{prop:delete}
If \(U\) is cofinite and \(p\in U\), there are finitely many complex linear functionals \(L_\nu\), each supported on at most four points of \(\calX\), such that
\begin{equation}\label{eq:deletion}
             K(U)-K(U\setminus\{p\})=\sum_\nu L_\nu^*L_\nu .
\end{equation}
\end{proposition}

\subsection{The rows affected by deletion}
Put \(U'=U\setminus\{p\}\), \(P_0=D_p(U)\), and write \(z=z_p\). Let \(z_1,\ldots,z_b\) be the vertices of \(P_0\) in positive order, with \(z_j=z(q_j)\) for \(q_j\in U'\).

The vertex relation is symmetric. More precisely, for \(q\in U'\),
\begin{equation}\label{eq:reciprocity}
  \begin{aligned}
  &q\text{ is visible from }p\text{ and }z_p(q)\text{ is a vertex of }D_p(U)\\
  &\quad\Longleftrightarrow\
  p\text{ is visible from }q\text{ and }z_q(p)\text{ is a vertex of }D_q(U).
  \end{aligned}
\end{equation}
Suppose the left side holds. Choose supporting lines at \(z(q)\) with outward unit normals \(u\) varying over an open arc. By \eqref{eq:empty} the exterior half-planes lift to disks avoiding \(U\). The inverses extend across their closures as in Lemma~\ref{lem:finite}, with \(p,q\) on the boundary. In the coordinate \(w=1/(z-z(q))\) we have
\[
     \re\bigl(\bar u(z-z(q))\bigr)=\frac{\re(uw)}{|w|^2}.
\]
The images are therefore the half-planes \(\re(uw)>0\), whose normals \(\bar u\) again vary over an open arc. Their inverses agree near infinity with the germ at \(q\). Since \(w\) differs from \(z_q\) by an affine map, \eqref{eq:empty} shows that the hull at \(q\) in this chart misses these half-planes. To prove visibility, shift one boundary slightly past \(0=w(p)\) using the extension across the closure, as in Lemma~\ref{lem:finite}. The extended inverse takes \(0\) to \(p\). Thus \(0\) belongs to the hull, and the original, unshifted lines support it there. The open arc of normals makes \(0\) a vertex. Interchanging \(p\) and \(q\) proves the converse.

Removing a point that is not extreme does not change a convex hull. Thus only the rows indexed by \(p,q_1,\ldots,q_b\) can change. We describe the change in the row indexed by \(q_j\) in terms of a triangulation of \(P_0\).

\begin{figure}[htb]
\centering
\begin{tikzpicture}[font=\small,line join=round]
 \begin{scope}[x=.89cm,y=.89cm]
 \fill[black!5] (0,0)--(2,0)--(3,3)--(0,2)--cycle;
 \draw[semithick] (0,0)--(2,0)--(3,3)--(0,2)--cycle;
 \draw[thick] (0,0)--(3,3);
 \foreach \x/\y/\pos/\s in {0/0/below left/{z_j},2/0/below/{z_{j+1}},3/3/above/{z_k},0/2/left/{z_{j-1}}}{
   \fill (\x,\y) circle (1.45pt) node[\pos] {\(\s\)};
 }
 \node at (1.85,1.12) {\(P_0\)};
 \end{scope}
 \draw[->,>=stealth] (3.48,1.30)--(5.95,1.30) node[midway,above] {\(w=1/(z-z_j)\)};
 \begin{scope}[xshift=7.06cm,yshift=2.56cm,x=.86cm,y=.86cm]
 \fill[black!7] (3,0)--(3.65,-2.75)--(2.35,-3.7)--(0,-3)--(1,-1)--cycle;
 \fill[black!18] (3,0)--(0,0)--(0,-3)--(1,-1)--cycle;
 \draw[semithick] (3,0)--(3.65,-2.75)--(2.35,-3.7)--(0,-3);
 \draw[thick,dashed] (3,0)--(0,0)--(0,-3);
 \draw[very thick] (3,0)--(1,-1)--(0,-3);
 \draw[->,>=stealth,very thick] (1.72,0)--(1.27,0);
 \draw[->,>=stealth,very thick] (0,-1.28)--(0,-1.73);
 \draw[->,>=stealth,very thick] (1.72,-.64)--(1.23,-.885);
 \draw[->,>=stealth,very thick] (.59,-1.82)--(.335,-2.33);
  \draw[teal,semithick,densely dotted,->,>=stealth] (0,0)--(2.92,-.73);
  \draw[teal,thick,->,>=stealth] (2,-.5)--(1.60,.30) node[above] {\(u\)};
  \fill[teal] (2,-.5) circle (1.65pt) node[below,inner sep=3.1pt] {\(w\)};
 \foreach \x/\y/\pos/\s in {0/0/above/{w(p)=0},3/0/above/{w_{j+1}},1/-1/below right/{w_k},0/-3/left/{w_{j-1}}}{
  \fill (\x,\y) circle (1.5pt) node[\pos] {\(\s\)};
 }
 \node at (2.37,-2.44) {\(Q'\)};
 \end{scope}
\end{tikzpicture}
\caption{The change in the polygon at \(q_j\) when \(p\) is deleted. On the left \(z_j=0\), \(z_{j+1}=2\), \(z_k=3+3\ii\) and \(z_{j-1}=2\ii\). Both circumdisks contain \(P_0\). On the right the dashed path from \(1/2\) to \(-\ii/2\) through \(w(p)=0\) is replaced by the solid path through \(w_k=(1-\ii)/6\). The dotted ray first meets \(Q'\) at \(w\), with outer normal \(u\). The rest of \(Q'\) is schematic.}
\label{fig:reciprocal}
\end{figure}
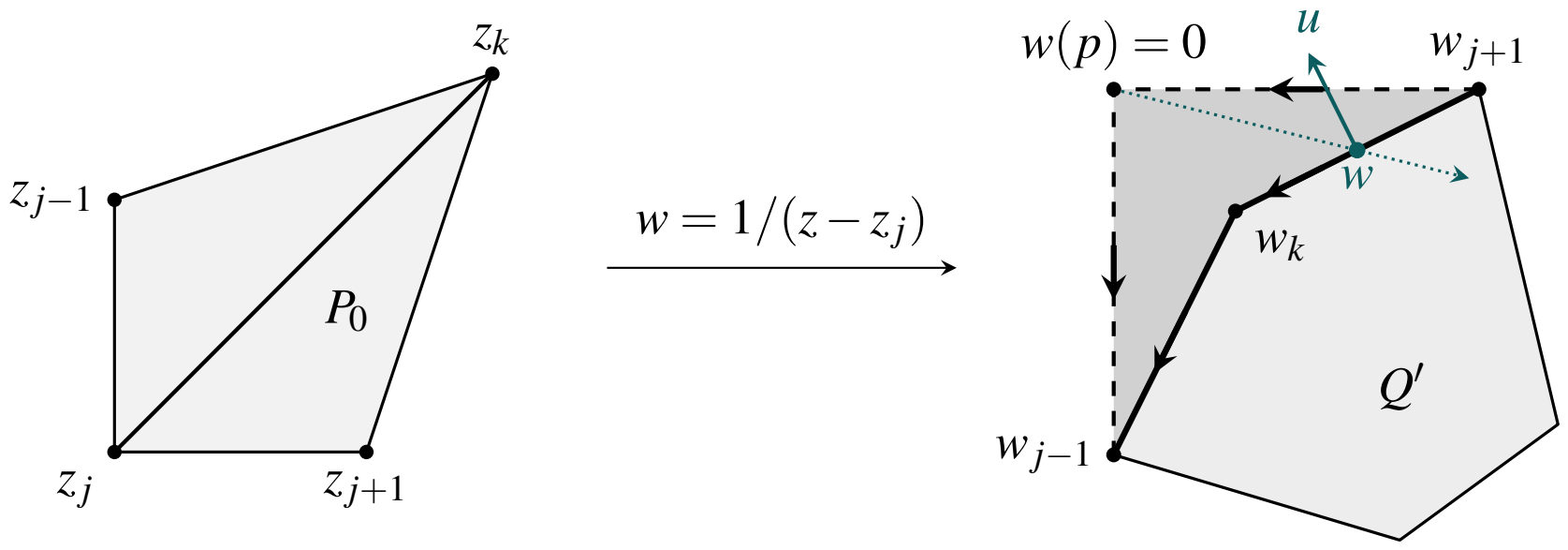

Choose a triangulation of \(P_0\) using its vertices such that every closed circumdisk of a triangle contains \(P_0\) (Figure~\ref{fig:reciprocal}). To construct one, project the upper faces of the convex hull of
\[
                 (\re z_k,\im z_k,|z_k|^2)\ \in\R^3
\]
and triangulate any nonsimplicial faces. An upper supporting plane gives an inequality \(|z_k|^2\le a\re z_k+b'\im z_k+c'\) for every vertex, with equality on the face. If the vertices are cocircular any triangulation works.

Fix \(q=q_j\). The developing coordinates \(w=1/(z-z_j)\) and \(z_q\) both send \(q\) to infinity. Thus \(w=\phi_j\circ z_q\) for a complex affine bijection \(\phi_j\). In the \(w\)-plane set
\[
       Q=\phi_j(D_q(U)),\qquad Q'=\phi_j(D_q(U')),\qquad
       w_k=\frac{1}{z_k-z_j}\quad(k\ne j).
\]
Here \(w(p)=0\), so \(Q=\conv(Q'\cup\{0\})\) by \eqref{eq:reciprocity}.

\begin{lemma}\label{lem:chain}
When \(p\) is deleted, the positively oriented boundary of \(Q\) changes to that of \(Q'\) by replacing the path
\[
          w_{j+1}\longrightarrow 0\longrightarrow w_{j-1}
\]
by the path from \(w_{j+1}\) to \(w_{j-1}\) through the \(w_k\) corresponding, in order, to the neighbors of \(z_j\) in the triangulation of \(P_0\). The two boundaries agree elsewhere, up to collinear subdivision. The points on the replacement path lift to the specified \(q_k\).
\end{lemma}

\begin{proof}
Let \(L=\conv\{w_k:k\ne j\}\). We first identify the part of \(Q'\) exposed to the origin, then determine its vertices and their lifts.

\smallskip
\noindent\emph{Supporting lines.}
For a compact convex set \(D\) put \(h_D(u)=\max_{w\in D}\re(\bar u w)\) for \(|u|=1\). Since \(h_Q(u)=\max\{h_{Q'}(u),0\}\), the change of support function occurs precisely where \(h_{Q'}(u)<0\). We claim that
\begin{equation}\label{eq:support}
 h_{Q'}(u)<0\ \Longleftrightarrow\ h_L(u)<0,\qquad
 h_{Q'}(u)=h_L(u)\quad\text{in these directions}.
\end{equation}

Fix \(s<0\). The half-plane \(H=\{w:\re(\bar u w)>s\}\) contains \(0\). In the \(z\)-coordinate it is the exterior, including infinity, of a closed Euclidean disk \(C\) through \(z_j\). The equivalence needed for \eqref{eq:support} is
\begin{equation}\label{eq:supporttest}
 H\cap Q'=\varnothing\quad\Longleftrightarrow\quad
 P_0\subset C\quad\Longleftrightarrow\quad H\cap L=\varnothing .
\end{equation}

Suppose \(H\cap Q'=\varnothing\). The lift of \(H\) by the inverse at \(q\) contains \(p\) by \eqref{eq:reciprocity}. In the \(z\)-plane this is the branch at \(p\) continued to the exterior of \(C\), and its image avoids \(U'\). Every finite point of that exterior belongs to an open Euclidean half-plane contained in the exterior. On each such half-plane this branch agrees with \(f_p\), since they agree near infinity. Its image misses \(p\) as well, since the half-plane does not contain infinity. Equation~\eqref{eq:empty} now shows that every such half-plane misses \(D_p(U)\). Thus \(P_0\subset C\).

Conversely, if \(P_0\subset C\), then \(f_p\) is defined on the exterior and across its bounding circle, since \(B_p\subset\Int P_0\). Its value at \(z_j\) is \(q\). Thus it gives the inverse at \(q\) on \(H\), and the lift avoids \(U'\) by \eqref{eq:hull}. This proves the first equivalence in \eqref{eq:supporttest}. The second simply tests containment of the vertices of \(P_0\) in \(C\). Varying \(s<0\) proves \eqref{eq:support}.

We need only the part of \(\partial Q'\) facing the origin. Equality of the support functions on an open interval of directions determines all exposed faces for those directions. Indeed, the left and right derivatives of \(h_D(e^{\ii\theta})\) are the minimum and maximum of \(\re(\overline{\ii e^{\ii\theta}}\,w)\) on the exposed face. Together with the support value these two numbers determine its endpoints. Thus \(Q'\) and \(L\) have identical exposed faces whenever the support value is strictly negative.

\smallskip
\noindent\emph{The first intersection on each ray.}
The rays from \(z_j\) through the other vertices span an angle less than \(\pi\). Taking reciprocals reverses their angular order. The extreme rays now pass through \(w_{j+1}\) and \(w_{j-1}\). They bound the cone from \(0\) over \(L\), and also the cone over \(Q'\) by \eqref{eq:support}. Indeed, a closed tangent half-plane through \(0\) is obtained by taking the limit of the strictly separating directions at either end of their interval.

For each triangle \(z_jz_kz_l\) of the chosen triangulation, the enclosing circumcircle maps to a line through \(w_k,w_l\). The side containing \(L\) excludes \(0\), since the original disk is bounded. With the outward unit normal \(u\) the support value is negative. Hence \([w_k,w_l]\) belongs to the exposed face of \(Q'\) by \eqref{eq:support}. For \(w\) on this segment and \(0\le t<1\),
\[
              \re(\bar u\,tw)=t h_{Q'}(u)>h_{Q'}(u).
\]
Thus \(w\) is the first point of \(Q'\) on the ray through \(w\). The angular intervals of the incident triangles have disjoint interiors and fill the entire angle at \(z_j\). Their images therefore give all first intersections, including those on the two extreme rays. In positive order on \(Q=\conv(Q'\cup\{0\})\) this replaces \(w_{j+1},0,w_{j-1}\) by the stated path. Any part of the boundary farther along an extreme ray is unchanged. For \(b=3\) the new path is a single segment. Coincident circumcircles only subdivide a segment, which leaves \eqref{eq:row} unchanged.

\smallskip
\noindent\emph{Identification of the lifts.}
Write \(f_q^w=f_q\circ\phi_j^{-1}\) for the visible inverse at \(q\) expressed in the \(w\)-coordinate. For an enclosing circumdisk as above the proof of \eqref{eq:supporttest} gives
\[
      f_q^w\bigl(1/(z-z_j)\bigr)=f_p(z)
\]
on its open exterior. The circle avoids \(B_p\), since \(B_p\subset\Int P_0\). The image support line avoids \(\phi_j(B_q)\), since \(\phi_j(B_q)\subset\Int Q'\) by Lemma~\ref{lem:finite}. Both inverses therefore extend across the two finite endpoints. Taking limits gives
\[
              f_q^w(w_k)=f_p(z_k)=q_k,\qquad
              f_q^w(w_l)=f_p(z_l)=q_l .
\]
The change of coordinates hence acts on the same tangent vectors at the specified lifts, even if other lifts have identical developed images.
\end{proof}

\subsection{Reduction to a finite triangulated sphere}\label{sec:sphere}
Lemma~\ref{lem:chain} identifies the affected rows on the actual lifts. This gives the pullback identity \eqref{eq:sphpull} below. The remaining calculation takes place on a finite triangulated sphere, where we use the triangle formula of David and Eynard \cite[Proposition~2.2]{DE} in our normalization.

\begin{proof}[Proof of Proposition~\ref{prop:delete}]
Adjoin the triangles \((\infty,z_{j+1},z_j)\) to the triangulation of \(P_0\), obtaining an oriented triangulated sphere. Identify \(\infty\) with \(p\). Use the coordinate \(1/z\) at infinity and \(z\) at the finite vertices. Let \(B_{\mathrm{sph}}\) denote the matrix in \eqref{eq:skew} for this sphere. For a velocity vector \(u\in\C^{b+1}\) let \(\lambda\) be the edge variation given by \eqref{eq:lambda}. Define \(K_{\mathrm{sph}}\) by
\[
    u^*K_{\mathrm{sph}}u=-\frac{1}{2\ii}\,
                           \bar\lambda^{\mathsf T}B_{\mathrm{sph}}\lambda .
\]

Let \(\rho_p\) restrict a finitely supported list \(a\) of lifted velocities to \(p,q_1,\ldots,q_b\) and express them in the sphere coordinates just chosen. Thus \(\rho_p a=(a_p,\dot z_1,\ldots,\dot z_b)\), where \(\dot z_j\) is the velocity at \(q_j\) in the chart \(z=z_p\). We claim that
\begin{equation}\label{eq:sphpull}
                    K(U)-K(U')=\rho_p^*K_{\mathrm{sph}}\rho_p .
\end{equation}

At \(\infty\), formula~\eqref{eq:row} gives the row at \(p\) for \(K(U)\), while the corresponding row of \(K(U')\) is zero. At \(z_j\) use \(w=1/(z-z_j)\). The exterior triangles contribute the path \(w_{j+1},0,w_{j-1}\) in the cyclic list of neighbors. The interior triangles contribute the reverse of the replacement path in Lemma~\ref{lem:chain}. Each oriented side \(w_k w_l\) contributes \(\tfrac12\im(\bar w_k w_l)\) to the signed area. This term and the velocity term in \eqref{eq:row} both change sign on reversing the side. On the common boundary arcs each vertex represents the same lift in both rows, since the inverse branch at \(q_j\) is independent of \(U\). Subdivide the common arcs at the union of the two sets of subdivision points. Their oriented contributions then cancel in the difference. Thus the row at \(z_j\) gives the old row minus the new row. In this computation \(z_j\) in the coordinate change is held at its initial value. The finite neighbor \(z_k\) has velocity \(-\dot z_k/(z_k-z_j)^2\) in \(w\), and the neighbor at infinity has velocity \(a_p\). Lemma~\ref{lem:chain} identifies their lifts. Affine covariance after Proposition~\ref{prop:negativeblock} converts the row and its test velocity back to the prescribed charts, giving the adjoint factor \(\rho_p^*\). All other rows of the difference vanish. This proves \eqref{eq:sphpull}.

Add the infinitesimal \M{} field \(a_p z^2\) to the velocities. Its coefficient at infinity in \(1/z\) is \(-a_p\), so the adjusted motion fixes infinity and has values
\[
                       v_j=\dot z_j+a_p z_j^2
\]
at the finite vertices. The form is unchanged by \M{} invariance of \eqref{eq:lambda} and the freedom of frames in Lemma~\ref{lem:quotient}. Take constant affine frames at finite vertices and the reciprocal frame at infinity. Then \(\lambda_{\infty j}=0\), so all exterior triangles contribute zero.

For each positively oriented finite triangle \(T=(i,j,k)\), interpolate \(v_i,v_j,v_k\) by the real affine function \(z\mapsto \alpha_T z+\beta_T\bar z+\gamma_T\). Its edge values in \eqref{eq:lambda} are
\[
          \lambda_{ij}=\alpha_T+
                    \beta_T\frac{\bar z_j-\bar z_i}{z_j-z_i}.
\]
Let \(\theta_i,\theta_j,\theta_k\) be the interior angles of \(T\). The contribution of \(T\) to the form is
\begin{align*}
 &\im\bigl(\bar\lambda_{ij}\lambda_{jk}
             +\bar\lambda_{jk}\lambda_{ki}
             +\bar\lambda_{ki}\lambda_{ij}\bigr)\\
 &\hspace{12mm}=|\beta_T|^2
             \bigl(\sin(2\theta_i)+\sin(2\theta_j)+\sin(2\theta_k)\bigr)\\
 &\hspace{12mm}=4|\beta_T|^2\sin\theta_i\sin\theta_j\sin\theta_k .
\end{align*}
Indeed the mixed terms in \(\alpha_T,\beta_T\) cancel after taking the imaginary part. The turn at \(j\) is \(\pi-\theta_j\), so the ratio of conjugate and ordinary edge differences turns by \(-2(\pi-\theta_j)\). The last equality follows from \(\theta_i+\theta_j+\theta_k=\pi\). Thus we may take
\[
                  L_T=2\sqrt{\sin\theta_i\sin\theta_j\sin\theta_k}\ \beta_T .
\]
Here \(\beta_T\) is complex linear in \(v_i,v_j,v_k\). In terms of the original velocities the only additional variable is \(a_p\). Thus \(L_T\circ\rho_p\) is supported on at most the four points \(q_i,q_j,q_k,p\). Summing over the finite triangles and using \eqref{eq:sphpull}, we obtain
\[
  a^*\bigl(K(U)-K(U')\bigr)a
     =\sum_T |L_T(\rho_p a)|^2 .
\]
This proves \eqref{eq:deletion} by polarization.
\end{proof}

\section{Positivity on the quotient}\label{sec:random}

A nonzero list of contact velocities on \(S\) lifts to a list with infinite support. Positivity on finitely supported lists in the cover would therefore be insufficient. We need no uniform spectral gap on the cover. We first decompose \(K(\calX)\) into positive semidefinite matrices by assigning distinct deletion times to the lifted contacts. We then prove absolute summability over a fundamental domain and pass to the quotient. For strict positivity we retain just the events in which one contact is deleted before the four corners of its rectangle.

\begin{theorem}\label{thm:positive}
The contact matrix \(K\) on \(S\) in \eqref{eq:blocks} is positive definite.
\end{theorem}

\subsection{Arbitrary sets of contacts}
An inequality between infinite Hermitian matrices means the corresponding inequality on every finite principal submatrix. The matrix \(K(\calX)\) is Hermitian by the lifted edge calculation of Proposition~\ref{prop:negativeblock} applied to finitely supported motions. By Proposition~\ref{prop:delete} so is \(K(U)\) for every cofinite \(U\).

\Needspace{9\baselineskip}
\begin{lemma}\label{lem:limit}
The matrices \(K(U)\) extend uniquely to all subsets \(U\subset\calX\), continuously entry by entry for pointwise convergence of indicator functions. For \(U'\subset U\) one has
\[
 K(\varnothing)=0,\qquad K(U')\le K(U),\qquad
 K(U)_{ii}=2\,\mathbf 1_{\{i\in U\}}\Area D_i(U).
\]
If \(p\in U\) and \(M=K(U)-K(U\setminus\{p\})\), then for every finite \(I\subset\calX\),
\begin{equation}\label{eq:four}
           \sum_{i,j\in I}|M_{ij}|\le 4\sum_{i\in I}M_{ii}.
\end{equation}
\end{lemma}

\begin{proof}
For cofinite sets the diagonal formula follows from \eqref{eq:row}, since distinct lifted points have independent velocities. Monotonicity follows by successive deletions.

\smallskip
\noindent\emph{Extension.}
For an arbitrary subset \(U\) put \(U_F=U\cup(\calX\setminus F)\), where the finite sets \(F\) increase to \(\calX\). The positive semidefinite matrices \(K(\calX)-K(U_F)\) increase, and their diagonal entries are bounded by those of \(K(\calX)\). For a positive semidefinite increment \(N\), the inequality \(|N_{ij}|^2\le N_{ii}N_{jj}\) gives entrywise convergence. Two exhaustions give the same limit because each finite set of either exhaustion lies in some member of the other. This defines \(K(U)\). Monotonicity passes to the limit, and \(K(\varnothing)=0\) since each row eventually vanishes.

\smallskip
\noindent\emph{Continuity.}
If \(U_k\to U\) pointwise, the sets \(D_i(U_k)\) converge to \(D_i(U)\) in Hausdorff distance. Outside any neighborhood of \(B_i\) only finitely many visible images occur, and every hull contains \(B_i\). Taking convex hulls does not increase Hausdorff distance. Continuity of area on compact convex sets proves the diagonal formula and diagonal continuity. Now both \(K(U_k)\) and \(K(U)\) lie between \(K(U_k\cap U)\) and \(K(U_k\cup U)\). The positive semidefinite difference of these bounds tends to zero on the diagonal. Cauchy--Schwarz again gives entrywise convergence. Cofinite sets are dense, so the continuous extension is unique.

\smallskip
\noindent\emph{The factor four.}
For a summand \(L^*L\) of \eqref{eq:deletion}, with coefficients \(L_i\), the Cauchy--Schwarz inequality gives
\[
                 \left(\sum_{i\in I}|L_i|\right)^2
                      \le4\sum_{i\in I}|L_i|^2
\]
because at most four coefficients are nonzero. The left side is the sum of the absolute values of the entries of \(L^*L\) on \(I\times I\). Sum over the squares, use the triangle inequality and pass to the cofinite approximations of \(U\) and \(U\setminus\{p\}\) with \(p\in F\). This gives \eqref{eq:four}.
\end{proof}

\subsection{Exhaustion by jumps}
Assign distinct numbers \(t_p\in(0,1)\) to the points of \(\calX\). For \(0\le t\le1\) put
\[
 U_t=\{p\in\calX:t_p>t\},\qquad
 M^p=K(U_{t_p}\cup\{p\})-K(U_{t_p}).
\]
These are the positive semidefinite jumps of the decreasing family \(K(U_t)\). The deletion times may be dense, so monotonicity alone does not imply that the jumps recover the entire matrix.

\begin{lemma}\label{lem:jumps}
For every assignment of distinct times and all \(i,j\in\calX\),
\begin{equation}\label{eq:jumps}
                 K(\calX)_{ij}=\sum_{p\in\calX}M^p_{ij},
\end{equation}
with absolute convergence.
\end{lemma}

\begin{proof}
\emph{Diagonal entries.}
Fix \(i\in\calX\) and let \(Z_i\) consist of the images \(z_i(q)\) of all contacts visible from \(i\). We first construct a single set \(N_i\) of area zero containing \(\partial D_i(U)\) for every \(U\subseteq\calX\). Let \(N_i\) be the union of \(\partial B_i\), \(Z_i\), the lines through pairs of distinct points of \(Z_i\) and the supporting lines of \(B_i\) through points of \(Z_i\). Each point of \(Z_i\) lies outside \(B_i\). Through it there are at most two lines supporting \(B_i\), determined by the extreme rays of the cone subtended by \(B_i\) at that point. Since \(Z_i\) is countable and \(\partial B_i\) has area zero by convexity, \(N_i\) has area zero.

Every extreme point of \(D_i(U)\) belongs to the compact generating set in \eqref{eq:hull}. None lies in \(\Int B_i\), so each lies in \(\partial B_i\cup Z_i\). A supporting line through a nonextreme boundary point cuts out a segment with extreme endpoints. If both endpoints belong to \(B_i\), the segment lies in \(\partial B_i\). If only one does, the line of the segment supports \(B_i\) and passes through a point of \(Z_i\). Otherwise both endpoints lie in \(Z_i\). Thus \(\partial D_i(U)\subseteq N_i\), even for degenerate hulls.

For \(x\in D_i(\calX)\setminus N_i\) put
\[
    b_x(t)=\mathbf 1_{\{i\in U_t\}}\,\mathbf 1_{\{x\in D_i(U_t)\}} .
\]
This function is nonincreasing, with \(b_x(0)=1\) and \(b_x(t_i)=0\). Membership of \(x\) is stable under Hausdorff convergence of compact convex sets whenever \(x\) is off the limiting boundary. An exterior point stays outside. For an interior point, approximate the vertices of a small triangle strictly enclosing it by points of the converging sets and use convexity.

By the Hausdorff convergence in the proof of Lemma~\ref{lem:limit}, \(b_x\) is right-continuous and its left limit at \(t>0\) is given by replacing \(U_t\) with \(\{p:t_p\ge t\}\). These sets agree except at deletion times. Hence the unique drop of \(b_x\) occurs at some \(t_p\), possibly \(t_i\), and
\[
           1=\sum_{p\in\calX}\bigl(b_x(t_p-)-b_x(t_p)\bigr).
\]
Integrate over \(D_i(\calX)\setminus N_i\) and multiply by two. Tonelli's theorem applies to the nonnegative summands. By the diagonal formula in Lemma~\ref{lem:limit}, the left side gives \(K(\calX)_{ii}\) and each term on the right gives \(M^p_{ii}\).

\smallskip
\noindent\emph{Off-diagonal entries.}
Every finite sum of the \(M^p\) is bounded above by \(K(\calX)\), by ordering the corresponding times and using monotonicity. Absolute convergence follows from \(2|M^p_{ij}|\le M^p_{ii}+M^p_{jj}\). The difference \(K(\calX)-\sum_p M^p\) is positive semidefinite on every finite principal submatrix and has zero diagonal. It therefore vanishes.
\end{proof}

\subsection{Mass transport}
\begin{proof}[Proof of Theorem~\ref{thm:positive}]
Identity~\eqref{eq:jumps} holds for every assignment of distinct deletion times. We randomize the times to make the law of the decomposition invariant under deck transformations.

Give the points independent uniform deletion times in \((0,1)\). These times are almost surely distinct, and the entries of \(M^p\) are measurable by Lemma~\ref{lem:limit}. Equivariance of the charts implies that the joint law of \(M^p_{ij}\) is invariant under simultaneous translation of \(i,j,p\) by any \(\gamma\in\Gamma\).

Let \(F_0\) contain one representative of each orbit in \(\calX\). For any nonnegative function \(b:\calX\times\calX\to[0,\infty]\) satisfying \(b(\gamma i,\gamma p)=b(i,p)\) we have
\begin{equation}\label{eq:transport}
 \sum_{i\in F_0}\sum_{p\in\calX} b(i,p)
 =\sum_{p\in F_0}\sum_{i\in\calX} b(i,p).
\end{equation}
Indeed, write the second index on the left as \(\gamma p_0\) with \(p_0\in F_0\), and use \(b(i,\gamma p_0)=b(\gamma^{-1}i,p_0)\). The action is free, so each term on the right occurs exactly once.

The absolute convergence in \eqref{eq:jumps} concerns a fixed pair \(i,j\). To sum also over \(j\), apply \eqref{eq:transport} to \(b(i,p)=\mathbb E\sum_j|M^p_{ij}|\). Using \eqref{eq:four} on increasing finite sets and monotone convergence gives
\begin{equation}\label{eq:summable}
\begin{aligned}
 \sum_{i\in F_0}\sum_{p,j\in\calX}\mathbb E|M^p_{ij}|
 &=\sum_{p\in F_0}\sum_{i,j\in\calX}\mathbb E|M^p_{ij}|\\
 &\le 4\sum_{p\in F_0}\sum_{i\in\calX}\mathbb E M^p_{ii}
 =4\sum_{i\in F_0}K(\calX)_{ii}<\infty .
\end{aligned}
\end{equation}
The last equality follows by applying \eqref{eq:transport} to \(b(i,p)=\mathbb E M^p_{ii}\) and then using \eqref{eq:jumps}.

Let \(a\) be a list of contact velocities on \(S\), and write \(\tilde a_i\) for the lifted coefficients. They are constant on each orbit and hence bounded. By \eqref{eq:summable}, the complex-valued function
\[
             b(i,p)=\mathbb E\sum_{j\in\calX}
                         \overline{\tilde a_i}\,M^p_{ij}\tilde a_j
\]
has absolutely summable terms in \eqref{eq:transport}. We may therefore apply the identity to its real and imaginary parts and interchange the sums and expectation. Using \eqref{eq:jumps} gives
\begin{equation}\label{eq:expectation}
\begin{aligned}
 a^* K a
 &=\sum_{i\in F_0}\sum_{j\in\calX}
                 \overline{\tilde a_i}\, K(\calX)_{ij}\tilde a_j\\
 &=\sum_{p\in F_0}\mathbb E
       \left[\sum_{i,j\in\calX}\overline{\tilde a_i}\, M^p_{ij}\tilde a_j\right]\ge0 .
\end{aligned}
\end{equation}
Indeed, for each \(p\in F_0\) the inner series is absolutely convergent almost surely by \eqref{eq:summable}. Its sums over \(I\times I\) are nonnegative for every finite \(I\subset\calX\) by Lemma~\ref{lem:limit}. Passing to an exhaustion proves the inequality.

\smallskip
\noindent\emph{Strict positivity.}
For a lifted contact \(p\) let \(N(p)\) consist of the four visible contacts at the corners of \(D_p\). Put
\[
  \Delta^p=K(\calX)-K(\calX\setminus\{p\}),\qquad
  E_p=\{t_p<t_q\ \text{for all }q\in N(p)\}.
\]
These five lifted points are distinct, even when some labels on \(S\) coincide. Hence \(\mathbb P(E_p)=1/5\).

If a cofinite set \(U\) contains all five points, then
\[
 D_p=\conv\{z_p(q):q\in N(p)\}
       \subseteq D_p(U)\subseteq D_p(\calX)=D_p.
\]
Choose the same diagonal of this rectangle in \eqref{eq:sphpull} for \(U\) and for \(\calX\). The two sphere matrices and the two restriction maps coincide. Thus \(K(U)-K(U\setminus\{p\})=\Delta^p\).

On \(E_p\) the set \(U_{t_p}\cup\{p\}\) contains the five points. Take finite sets \(F_n\) containing \(p\) and increasing to \(\calX\). Apply the identity to \(U_n=(U_{t_p}\cup\{p\})\cup(\calX\setminus F_n)\). Lemma~\ref{lem:limit} applied to \(U_n\) and \(U_n\setminus\{p\}\) gives \(M^p=\Delta^p\) on \(E_p\). Retaining \(E_p\) in the nonnegative expectation for each \(p\) in \eqref{eq:expectation} yields
\begin{equation}\label{eq:strict}
                 a^*Ka\ \ge\ \frac15\sum_{p\in F_0}
                       \tilde a^*\Delta^p\tilde a .
\end{equation}
Each term on the right is a finite sum. No independence between the events \(E_p\) is needed.

Suppose \(a^*Ka=0\). Each term in \eqref{eq:strict} vanishes, and by equivariance this holds at every lift. At \(p\) use the coordinate \(z=z_p\). By the square decomposition in Proposition~\ref{prop:delete}, the two affine interpolants of \(\dot z_j+\tilde a_p z_j^2\) on the triangles of \(D_p\) have \(\beta_T=0\). They are complex affine and agree at the two endpoints of their common diagonal. Hence they are a single map \(z\mapsto\alpha_p z+\gamma_p\). The velocities at the five points are the values of the infinitesimal \M{} field
\[
          W_p=(\alpha_p z+\gamma_p-\tilde a_p z^2)\,\partial_z .
\]
Its coefficient at infinity in \(1/z\) is \(\tilde a_p\).

Express these fields in a single developing coordinate on the sphere. The endpoints of a strip edge lie on a common triangular interstice. Both five-point sets contain its three contacts, whose developed images are distinct. Two infinitesimal \M{} fields agreeing at three distinct points coincide. The lifted strip edges form a connected graph, since the contacts of each packing disk form a cycle and the cycles of tangent disks meet. We obtain one field \(W\) on the sphere.

Let \(\dev\) be the chosen developing map and \(\mathrm{hol}\) its holonomy. Equivariance of the velocities and the same three-point argument give \(\mathrm{hol}(\gamma)_*W=W\) for every \(\gamma\in\Gamma\). Thus
\[
                  x\longmapsto(\dd\dev_x)^{-1}W(\dev(x))
\]
descends to a holomorphic vector field on \(S\). The holomorphic tangent bundle has degree \(2-2g<0\), so this field vanishes. Its values at the contacts give \(a=0\).
\end{proof}

\smallskip
\noindent\emph{Remark.}
Let \(H=\operatorname{diag}(h_p)_{p\in F_0}\). In the contact coordinates we have \(K+\overline K=4H\), where the bar denotes entrywise conjugation.
Fix \(p\in F_0\). In \(z=z_p\) write \(z_j=z(q_j)\) for the four corners of \(D_p\), starting at \(0\) in counterclockwise order. Set \(s=1\) on the left side and \(s=-1\) on the right. At \(q_j\) one packing disk is a vertical half-plane. The other is tangent to both sides of the unit strip and has center \(z_j+s/2\) and radius \(1/2\). Thus \(w=s/(z-z_j)\) takes the two disks to \(\re w<0\) and \(\re w>1\). The change to \(z_{q_j}\) fixes infinity and preserves the unordered pair of lines. Thus \(z_{q_j}=\varepsilon w+b\) with \(\varepsilon=\pm1\) and \(b\in\C\). Since \(1/z_{q_j}\) has derivative \(\varepsilon s\) in \(z\) at \(z_j\), we obtain \(\tilde a_{q_j}=\varepsilon s\,\dot z_j\).

After cancellation of collinear subdivisions, \eqref{eq:row} becomes
\[
          (Ka)_p=2h_pa_p+\ii(\dot z_2-\dot z_1+\dot z_4-\dot z_3).
\]
Each corner therefore contributes a coefficient \(\pm\ii\). Coefficients with the same label on \(S\) add, so \(K-2H\) is purely imaginary, proving the claim.

By Theorem~\ref{thm:positive}, \(K\) and \(\overline K\) are positive definite. Hence \(T=H^{-1/2}KH^{-1/2}\) satisfies \(0<T<4I\). The spectral theorem gives \(T^2<4T\), or \(KH^{-1}K<4K\). Thus
\[
                 \sum_{p\in F_0}\frac{|(Ka)_p|^2}{h_p}<4\,a^*Ka
                 \qquad(a\ne0).
\]

\section{Transversality and orientation}\label{sec:orientation}

Equation~\eqref{eq:cancel} applies to the angle equations \(Y(q,a)=0\), whereas the local degree in \eqref{eq:count} is defined by \(\dd F_\tau\). We now obtain these two systems by eliminating different variables from a single linear system. Keeping track of the signs of the pivots permits comparison across distinct components of \(\calP_\tau\).

\subsection{Coordinates on the angle space}
Fix one of the two incident interstices at each contact, as in Figure~\ref{fig:rectangle}. For \(y\in\Image B\), retain its entries on all fan diagonals. At \(p\in P\) also retain the sum \(\ell_p(y)\) of its two strip entries bordering the chosen interstice at \(p\).

\begin{lemma}\label{lem:anglecoords}
The entries on the fan diagonals and the \(m\) sums \(\ell_p\) form a linear coordinate system on \(\Image B\).
\end{lemma}

\begin{proof}
Suppose these entries and sums vanish. By Lemma~\ref{lem:quotient} the four strip entries at \(p\) sum to zero. The sum for the other interstice therefore vanishes as well. Around any triangular interstice, all three pairwise sums of its three strip entries now vanish, forcing all three entries to be zero. This proves injectivity. The number of coordinates is \(m+2d+m=2n=\dim_\R\Image B\).
\end{proof}

\Needspace{11\baselineskip}
\subsection{Two eliminations}
Orient \(\calU_\R\) by its complex structure and choose an orientation of \(\Image B\). Fix the same choices of fans, incident interstices and orderings at every packing with nerve \(\tau\).

\begin{lemma}\label{lem:comparison}
At a packing over \(c\) there is an isomorphism \(\ker Y\simeq\ker\dd F_\tau\) preserving the projective variation in \(H(c)\). There is a sign \(\varepsilon_\tau\in\{1,-1\}\), depending only on the combinatorial choices and orientations, such that at every invertible point
\begin{equation}\label{eq:signcompare}
             \sgn\det\dd F_\tau=\varepsilon_\tau\,\sgn\det Y .
\end{equation}
\end{lemma}

\begin{proof}
Use the projective, disk and contact variables together. There are \(2d+3v+2m=3m\) real variables. At each contact we impose three real equations requiring the point to lie on both circles and the tangent directions to agree. The two reductions of the linearized system have the following sizes.
\[
\begin{array}{lcc}
 \text{Variables eliminated} & \text{Remaining map} & \text{Real matrix size}\\[2pt]
 \text{Contact velocities} & \dd F_\tau & m\times m\\
 \text{Disk variations} & Y & 2n\times 2n
\end{array}
\]
Here \(3m-3v=2m+2d=2n\). Both reductions retain the same copy of \(H(c)\).

Use coordinates \(\xi+\ii\eta=1/z\) at a contact in Figure~\ref{fig:rectangle}. Write the boundaries as \(\xi=f_L(\eta)\) and \(\xi=f_R(\eta)\). At the initial configuration \(f_L=0\), and the right circle satisfies \(\xi=\xi^2+\eta^2\). In particular,
\[
       f_L'(0)=f_R'(0)=0,\qquad f_R''(0)-f_L''(0)=2.
\]
Continue the chart smoothly under variation of the projective structure. With \(\dot\xi,\dot\eta\) denoting the total coordinate speeds of the point, the rows of the linearized system are
\begin{equation}\label{eq:three}
 \begin{aligned}
 I_L&=\dot\xi-\dot f_L(0),\qquad I_R=\dot\xi-\dot f_R(0),\\
 J_p&=\dot f_R'(0)-\dot f_L'(0)+2\dot\eta .
 \end{aligned}
\end{equation}

Let \(L_x\) denote the matrix of \eqref{eq:three} for all contacts at the packing \(x\). Order the variables by projective, disk and contact variations, with the orientations of Section~\ref{sec:equations} and the complex orientations at the contacts. Order the rows by contacts, using \(I_L,J_p,I_R\) in that order. We compare determinants by row operations before making any rank assumption.

\smallskip
\noindent\emph{Elimination of the points.}
Use \(I_L,J_p\) as pivots at each contact. The determinant on the two point coordinates is positive, since the coordinate change is conformal and the diagonal factors are \(1,2\). Replace \(I_R\) by
\[
                  I_L-I_R=\dot f_R(0)-\dot f_L(0).
\]
The critical point near zero of \(f_R-f_L\) depends smoothly on the two circles since their second derivatives differ by two. The derivative of the critical value is precisely \(I_L-I_R\). For independent circles the critical value and \(F_e\) vanish on the same smooth tangency hypersurface. To compare their differentials, translate the right disk by \(t\) in the positive \(\xi\)-direction. The critical value is then \(t\). Approximating the left half-plane by disks of radius \(R\) centered at \((-R,0)\), the Euclidean formula for inversive distance gives
\[
     F_e(t)=\lim_{R\to\infty}
       \frac{(R+1/2+t)^2-(R+1/2)^2}{2R(1/2)}=2t .
\]
Thus \(\dd F_e=2(I_L-I_R)\) in this normalization. This identity of covectors pulls back to the chosen disk variables, including for a loop of the nerve. Up to fixed permutations, this reduction has only positive pivot and scale factors and one row sign change per contact.

\smallskip
\noindent\emph{Elimination of the disks.}
For each chosen lift \(D\) of a packing disk, list the contacts \(p_1,\ldots,p_b\) in positive order with the fan based at \(p_1\). Let \(R_{D,k}\) be the normal displacement of \(p_k\) relative to the moving boundary, positive towards the interior. With the scale of \eqref{eq:three} it equals \(-I_L\) on the left disk and \(I_R\) on the right disk. A change of conformal coordinates multiplies each such displacement by a positive factor.

The first three rows \(R_{D,1},R_{D,2},R_{D,3}\) determine the disk motion for fixed projective and point motions. Indeed, put the disk in the upper half-plane with the first three contacts at \(0,1,2\). Linearizing
\[
                  y=u_0+u_1x+u_2(x^2+y^2)
\]
at \(u_0=u_1=u_2=0\) gives the normal displacements \(u_0+u_1x+u_2x^2\) of a circle. The matrix on the disk variables is the negative of evaluation at \(0,1,2\), up to positive row factors. Evaluation has Vandermonde determinant \(2\). The orientation of this disk chart relative to the spherical disk coordinates is fixed, since the normalizing \M{} maps preserve the disk orientation. Use these three rows as pivots.

\smallskip
\noindent\emph{Replacing the remaining incidence rows.}
For \(3\le j\le b-1\) normalize the moving triple \(p_1,p_{j-1},p_j\) to \(0,1,\infty\). Initially the oriented disk is the upper half-plane and the coordinate \(r_j\) of \(p_{j+1}\) is negative real. On the edge from \(p_1\) to \(p_j\) the left third vertex is \(p_{j+1}\), the right one \(p_{j-1}\). With this convention,
\begin{equation}\label{eq:fanrow}
  \im x_{p_1p_j}
    =\frac{c_j}{r_j}R_{D,j+1}
      +\sum_{k\in\{1,j-1,j\}} c_{jk}R_{D,k},
             \qquad c_j>0 .
\end{equation}
Here \(c_j\) converts the normal scale at \(p_{j+1}\) to the new coordinate and \(c_{jk}\) are real. In fact \eqref{eq:angle} gives the imaginary velocity of \(p_{j+1}\) divided by \(r_j\). Its velocity normal to the real axis is the sum of its motion relative to the disk and the normal motion of the disk there. The latter is a linear combination of the three earlier errors by three-point evaluation, since the three normalized points are stationary. The evaluation argument with a point at infinity follows by a fixed change of coordinate making all three points finite. Thus \eqref{eq:fanrow} is a triangular change of rows with negative diagonal, one row for each fan diagonal.

\smallskip
\noindent\emph{Replacing the tangency rows.}
At \(p\) take the chosen interstice to be the lower one in Figure~\ref{fig:rectangle}. Write \(\theta_L,\theta_T,\theta_R\) for the tangent directions of the left packing circle, the circumcircle of the three interstice contacts and the right packing circle. Measure directions modulo \(\pi\) in \(1/z\). For a variation \(u=(q,a)\) with vanishing incidence errors, the two strip edges directed away from \(p\) have the left and right circles in the respective orders \((L,T)\) and \((T,R)\). Therefore
\[
 \ell_p(Yu)=(\dot\theta_L-\dot\theta_T)+(\dot\theta_T-\dot\theta_R)
           =\dot\theta_L-\dot\theta_R=J_p .
\]
The last equality follows by differentiating \(\arg(f'(\eta)+\ii)\) at zero slope and using \eqref{eq:three}.

For \(D=L,R\) let \(T_D\) be the fan triangle bordering the corresponding strip edge. Write \(\xi=g_D(\eta)\) for its circumcircle near \(p\) and put \(r_D=\dot g_D-\dot f_D\). Since \(g_D=f_D\) initially, the variation of the tangent angle of the circumcircle minus that of the packing circle at the same moving parameter \(\eta\) is \(\delta_D=-r_D'(0)\). For arbitrary motions the strip angles use the fan circumcircles. Thus, with \(k\in T_D\) denoting the three corner indices,
\[
   \ell_p(Yu)-J_p=\delta_L-\delta_R,\qquad
   \delta_D=\sum_{k\in T_D} b_{D,k}R_{D,k}
\]
for fixed real coefficients \(b_{D,k}\). To verify the second identity, choose a \M{} chart taking the initial disk to the upper half-plane and the three corners to distinct finite points \(x_k\). The difference of the normal velocities is a polynomial \(P_D\) of degree at most two. Its values at \(x_k\) are positive multiples of \(R_{D,k}\), since the moving corners lie on the circumcircle. Along the initial boundary, with real coordinate \(x(\eta)\), we have \(P_D(x(\eta))=\rho(\eta)r_D(\eta)\) for a smooth nonvanishing factor \(\rho\) near zero, the normal component of the coordinate derivative in the \(\xi\)-direction. Thus \(r_D'(0)\) is a linear combination of the value and derivative of \(P_D\) at \(x(0)\). Quadratic interpolation proves the identity. Replacing \(J_p\) by \(\ell_p(Yu)\) therefore adds only incidence rows and has diagonal coefficient one. We may make these additions before the change of rows in~\eqref{eq:fanrow}.

These are identities of linear forms on independent lifted incidences. They remain identities after restriction to equivariant motions, including repeated labels. After the disk pivots are removed the remaining rows represent \(Y\) in the coordinates of Lemma~\ref{lem:anglecoords}.

\smallskip
\noindent\emph{Comparison.}
Each set of pivot equations uniquely recovers the eliminated variables, and neither elimination changes the projective variation. This identifies the two kernels. In oriented bases the determinant identities are
\[
              \det L_x=\alpha_x\det(\dd F_\tau)_x
                      =\beta_x\det Y_x,\qquad \alpha_x\beta_x\ne0 .
\]
The first reduction has the fixed signs described above. In the second, changing to inward normals, evaluating the ordered triples and applying \eqref{eq:fanrow} all have fixed signs. Row and column permutations and the coordinates in Lemma~\ref{lem:anglecoords} depend only on the initial choices. Hence \(\varepsilon_\tau=\sgn(\beta_x/\alpha_x)\) is independent of \(x\), proving \eqref{eq:signcompare}.
\end{proof}

\subsection{The signature and the local sign}
We now apply \eqref{eq:cancel}. We orient \(W\) by the symplectic volume form \(\Omega^n/n!\).

\begin{proof}[Proof of Theorem~\ref{thm:local}]
Proposition~\ref{prop:positiveblock} and Theorem~\ref{thm:positive} give \(A>0\) and \(K>0\). For \(Y(q,a)=0\), equation~\eqref{eq:cancel} therefore gives \(q=a=0\). Lemma~\ref{lem:comparison} identifies the two kernels, so \(Y\) and \(\dd F_\tau\) are invertible. By Lemma~\ref{lem:regular} and equality of dimensions, \(\dd\pi_\tau\) is invertible as well.

It remains to compare signs. The form \(\calH\) is nonsingular by Lemma~\ref{lem:pull}. Completing the square gives the congruence
\[
               \calH\ \sim\ A\oplus\bigl(-K-C^*A^{-1}C\bigr).
\]
Since \(K>0\) and \(C^*A^{-1}C\ge0\), the second block is negative definite. Thus the signature, in the order positive then negative, is \((d,m)\).

In a complex diagonalizing basis each diagonal entry \(\rho\) contributes \(-\rho\) on its oriented real coordinate plane to the form \(-\im\calH\). A complex change of basis preserves real orientation. Taking the \(n\)-th exterior power in \eqref{eq:realpull} therefore gives \(\sgn\det Y_0=(-1)^d\). Since \(Y=BY_0\), equation~\eqref{eq:signcompare} yields
\[
              \sgn\det\dd F_\tau
              =\varepsilon_\tau\,\sgn\det(B:W\to\Image B)\,(-1)^d .
\]
Every factor is independent of the packing. No connectedness assumption on \(\calP_\tau\) enters this calculation.
\end{proof}

\smallskip
\noindent\emph{Remark.}
For Theorem~\ref{thm:local} one can replace \(K>0\) by \(K\ge0\) from \eqref{eq:expectation} if one uses the immersion theorem of Bonsante and Wolf \cite[Theorem~7.1]{BW}. Indeed, if \(Y(q,a)=0\), then \eqref{eq:cancel} and \(A>0\) give \(q=0\). The isomorphism in Lemma~\ref{lem:comparison} preserves \(q\), and Lemma~\ref{lem:regular} makes the projection of \(\ker\dd F_\tau\) to \(H(c)\) injective. Hence \(a=0\). Thus \(Y\) is invertible and \(\calH\) is nonsingular by Lemma~\ref{lem:pull}. Its Schur complement \(-K-C^*A^{-1}C\) is then nonsingular and negative semidefinite, hence negative definite. The signature and the sign computation are unchanged.

\Needspace{16\baselineskip}
\section{Compactness with at most one quadrilateral}\label{sec:compact}

We prove properness for triangular packings and for configurations obtained by omitting one diagonal. The first case supplies the degree in Section~\ref{sec:equations}. The second gives the compactness needed to compare two completions in Section~\ref{sec:degree}.

\subsection{The cell decomposition and its lifted graph}
\begin{figure}[htb]
\centering
\begin{tikzpicture}[x=1cm,y=1cm,font=\small]
 \foreach \d/\lab in {0/{\tau_0},4.1/{G},8.2/{\tau_1}}{
   \begin{scope}[xshift=\d cm]
   \draw[semithick] (0,0)--(2.4,0)--(2.15,1.55)--(.25,1.55)--cycle;
   \foreach \x/\y/\pos/\s in {0/0/left/A,2.4/0/right/B,2.15/1.55/right/C,.25/1.55/left/D}{
     \fill (\x,\y) circle (1.5pt) node[\pos] {\(\s\)};
   }
   \node at (1.2,-.42) {\(\lab\)};
   \end{scope}
 }
 \draw[thick] (0,0)--(2.15,1.55);
 \draw[thick] (10.6,0)--(8.45,1.55);
 \draw[->,>=stealth] (2.72,.78)--(3.85,.78);
 \draw[<-,>=stealth] (6.77,.78)--(7.9,.78);
\end{tikzpicture}
\caption{The two completions of \(G\). No path of packings between them is assumed.}
\label{fig:flip}
\end{figure}
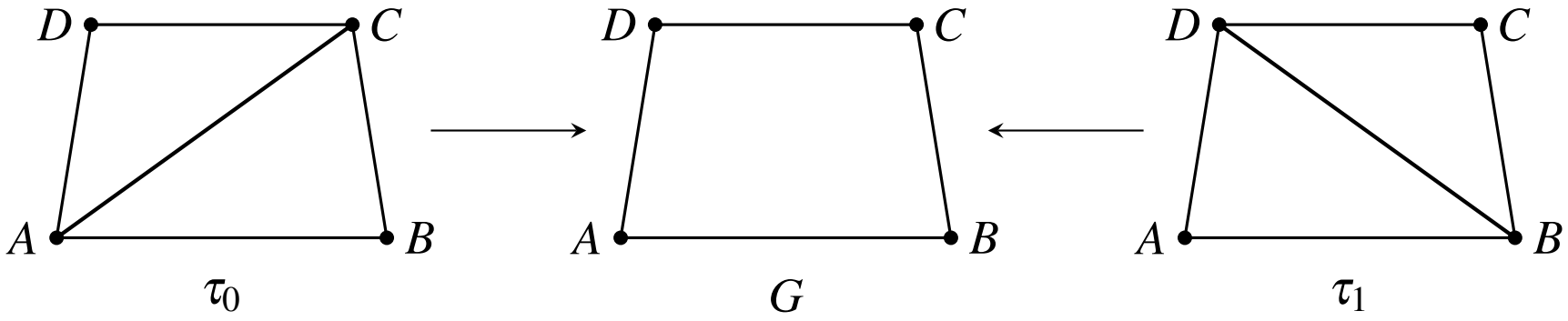

Let \(\tau_0\) and \(\tau_1\) be the two triangulations. Write \(G\) for the cell decomposition obtained by omitting the diagonal and \(\widetilde G\) for the one-skeleton of its lift to \(X\). The flips used here satisfy the following conditions.
\begin{itemize}
\item The two triangles being joined are distinct, and every lifted quadrilateral has four distinct vertices and four retained sides.
\item Both completed triangulations have simplicial universal lifts.
\item On \(S\), the set of endpoint labels of one diagonal is disjoint from the set of endpoint labels of the other.
\end{itemize}
Figure~\ref{fig:flip} shows both completions. The ends of one diagonal may have the same label on \(S\). Section~\ref{sec:degree} shows that these flips, face insertions and their inverses suffice. We also allow \(G\) itself to be a triangulation with simplicial lift.

Connelly and Gortler \cite[Lemma~5.3]{CG} proved that a maximal planar graph remains three-connected after a flippable edge is removed. We need an analogue for the infinite graph \(\widetilde G\), where a flip removes a whole orbit of diagonals. It will rule out collapse in Proposition~\ref{prop:compact}, since at most two disks with disjoint interiors can pass through a point of collapse.
\begin{lemma}\label{lem:connect}
The lifted graph \(\widetilde G\) is connected after removal of any set of at most two vertices.
\end{lemma}

\begin{proof}
If a quadrilateral is present, its opposite vertices in a lift are nonadjacent in \(\widetilde G\). They are opposite in at most one lifted quadrilateral. Indeed, adding the corresponding diagonal gives a simplicial lift, and a pair cannot occur with both diagonal types by disjointness of the endpoint labels.

Fix a vertex \(w\). Join consecutive neighbors of \(w\) along their common face boundary, avoiding \(w\). The path has length one for a triangle and two for a quadrilateral. These paths, taken in cyclic order, allow us to replace every passage through \(w\) by a path avoiding it.

Now fix \(z\ne w\). If \(z\) is adjacent to \(w\), it occurs only as the common endpoint of two consecutive paths, since opposite vertices are nonadjacent. Otherwise \(z\) can interrupt at most one path by the uniqueness of the quadrilateral. The remaining neighbors of \(w\) are still joined without using \(z\) or \(w\). Start with a path avoiding \(z\), which exists by the single-vertex argument, and replace each passage through \(w\) as above.
\end{proof}

\Needspace{7\baselineskip}
\subsection{The configuration space}\label{sec:configG}
For \(c\in\T(S)\) let \(\calK_G(c)\subset\calM_c(V)\) consist of the marked configurations of disks with pairwise disjoint interiors on \(X\) whose prescribed contacts realize \(G\) in its given isotopy class. For a triangulation, require precisely the prescribed contacts. If there is a quadrilateral, the only additional contact allowed is a completion by one of its two diagonals, equivariantly on the lifts. No modulus or developed image is prescribed for the quadrilateral interstice. For \(L\subset\T(S)\) put
\[
        \calK_G[L]=\{(c,x): c\in L,\ x\in\calK_G(c)\}
\]
in the total configuration space of Section~\ref{sec:equations}. The topology records the projective structure and smooth convergence, up to parametrization, of the chosen closed disks in \(X\).

\subsection{A bound for the grafting lamination}
We use Thurston's coordinates \((h,\lambda)\) on the space of projective structures. Here \(h\) is a marked hyperbolic metric and \(\lambda\) is a measured geodesic lamination. Write \(\operatorname{Gr}_\lambda h\) for the projective structure obtained by grafting and \(\operatorname{gr}_\lambda h\) for its underlying conformal structure \cite[Section~4]{Dumas}. For a closed curve class \(\gamma\), denote its geometric intersection number with \(\lambda\) by \(i(\lambda,\gamma)\).

For a triangulated packing, Kojima, Mizushima and Tan \cite[proof of Lemma~3.1]{KMT2} bound the transverse measure along each edge by \(\pi\). Schlenker and Yarmola \cite[Lemma~4.1]{SY} use overlapping disks and support planes in a hyperbolic end. We derive the bound \(\pi k\) for a closed path of \(k\) edges by estimating how far a single round disk extends across the grafting cylinders. This argument also applies when a quadrilateral interstice is present.

\begin{lemma}\label{lem:grafting}
For a configuration in \(\calK_G(c)\) with projective structure \(\operatorname{Gr}_\lambda h\), every closed edge path of length \(k\) in \(G\) representing \(\gamma\) satisfies
\begin{equation}\label{eq:bending}
                         i(\lambda,\gamma)\le \pi k .
\end{equation}
If \(L\subset\T(S)\) is compact, the projective structures of the configurations in \(\calK_G[L]\) lie in a compact set.
\end{lemma}

\begin{proof}
We first measure how far one round disk can extend across the cylinders of a grafted multicurve. We then approximate the lamination, retaining a finite chain of overlapping disks.

\smallskip
\noindent\emph{The tree of a weighted multicurve.}
The estimate is immediate for \(\lambda=0\). Suppose first that \(\lambda\) is a nonempty finite union of disjoint simple closed geodesics with positive weights. Cut the hyperbolic plane along their lifts. The complementary regions give the vertices of a tree \(T\), with an edge for each separating lift and length equal to its weight. Indeed the graph is connected and removal of any edge disconnects it. Give \(T\) its path metric \(d_T\).

In the grafted universal cover each cut is replaced by a band of width \(t\), the weight of that geodesic. In suitable developing coordinates the band has the form
\[
       (s,\theta)\longmapsto z=\exp(s+\ii\theta),
       \qquad s\in\R,\quad \theta_0\le\theta\le\theta_0+t
\]
\cite[Section~4.1]{Dumas}. The angle is real even if the band wraps around its image. Collapse each closed hyperbolic region to its vertex and each line of constant \(\theta\) to the point at distance \(\theta-\theta_0\) along the corresponding edge. This defines a continuous equivariant map \(b:X\to T\). For a deck transformation \(\gamma\) and any \(y\in T\),
\[
                       i(\lambda,\gamma)\le d_T(y,\gamma y).
\]
Indeed, if the geodesic representative crosses the multicurve, its axis in the hyperbolic plane meets each lift at most once. The resulting path in \(T\) is a line along which \(\gamma\) translates by the sum of the crossed weights in one period. Projection onto that line gives the inequality. If there are no transverse crossings, the intersection number is zero.

\smallskip
\noindent\emph{One disk.}
For every relatively compact round disk \(D\) in \(X\) we claim that
\begin{equation}\label{eq:bandbound}
                 d_T(b(x),b(y))<\pi\qquad (x,y\in D).
\end{equation}
Orient the segment in \(T\) from \(b(x)\) to \(b(y)\). Consider only edges traversed for positive length. At most the first and last of these are traversed only partially. Each other edge contributes at least the minimum weight, so only finitely many occur. In each band choose the coordinate so that \(\theta\) increases in the direction of traversal, replacing \(z\) by \(1/z\) if necessary. The image under \(b\) of any path in \(D\) from \(x\) to \(y\) contains the oriented segment. Over an interior point of a traversed edge the fibre of \(b\) is exactly one line of constant \(\theta\), so the path meets that line. Approaching either end of the traversed interval and using compactness of the path gives an intersection with the corresponding limiting line as well.

In these coordinates the developed disk is a bounded Euclidean disk
\(\{|z-\zeta|<r\}\) with \(|\zeta|>r\). To see this, take one of the lines just met. It is a lift of a closed curve in a grafting cylinder, hence proper in \(X\), and develops bijectively to a ray from \(0\) to \(\infty\). A component of its intersection with \(D\) is an interval with both endpoints at finite values of \(s\), since \(\overline D\) is compact. The endpoints map to the boundary of the developed disk by \cite[Lemma~3.2]{BW}. A half-plane or the exterior of a Euclidean disk cannot cut a bounded interval away from both ends of a ray. A bounded disk with \(0\) in its closure cannot do so either.

Choose a real argument \(\theta_*\) of \(\zeta\). Each angle \(\theta\) in the traversed interval satisfies
\[
     |\theta-\theta_*-2\pi n|<\arcsin(r/|\zeta|)<\pi/2
     \qquad\text{for some } n\in\mathbb Z,
\]
since the corresponding ray meets the open disk. The intervals for different \(n\) are disjoint. By connectedness a single \(n\) works throughout the traversal, even when the full band has width greater than \(2\pi\). Thus
\(\phi=\theta-\theta_*-2\pi n\in(-\pi/2,\pi/2)\)
increases by exactly the length traversed in \(T\). Rotating and scaling the coordinate leaves \(\phi\) unchanged.

\smallskip
\noindent\emph{Passage across a hyperbolic region.}
We show that \(\phi\) cannot decrease when passing from one band to the next. Use a single developing map for both bands and the intervening hyperbolic region. Normalize this region in the upper half-plane so that the first side is the positive imaginary axis and the region lies to its left. The next side is disjoint from this axis and lies in \(\re z<0\). Both sides are met by \(D\). In this coordinate write \(\zeta=a+\ii b_0\) for the center of the developed disk. We have \(b_0>0\) since the disk meets the positive imaginary axis and misses \(0\). At the first side \(\tan\phi=a/b_0\).

If the second side is a vertical line \(\re z=s<0\), translation increases the ratio to \((a-s)/b_0\). Otherwise let the side have real center \(s\), radius \(R\) and endpoints \(B=s-R<A=s+R\le0\), as in Figure~\ref{fig:bands}. Put
\[
                w=\frac{z-A}{z-B}.
\]
The second side becomes the positive imaginary axis, with the common region on its right. Thus the argument increases on entering the second band. This choice orders the two ends \(0,\infty\) and leaves only the freedom to rotate and scale. The preceding ray argument in the \(w\)-coordinate excludes \(A,B\) from the closed developed disk in the \(z\)-coordinate. Substitution in \(|z-\zeta|<r\) gives the new center
\[
              \zeta'=\frac{(\zeta-A)\overline{(\zeta-B)}-r^2}{|\zeta-B|^2-r^2}.
\]
In particular \(\im\zeta'=2Rb_0/(|\zeta-B|^2-r^2)>0\). For the new value \(\phi'\) we obtain
\[
       \tan\phi'-\tan\phi
       =\frac{\re \zeta'}{\im \zeta'}-\frac{a}{b_0}
       =\frac{|\zeta-A|^2-r^2-2RA}{2Rb_0}>0 .
\]
Thus the increases within the bands sum to at most the difference of the final and initial values of \(\phi\), which is less than \(\pi\). This proves \eqref{eq:bandbound}, including the trivial case of a segment of length zero.

\begin{figure}[htb]
\centering
\begin{tikzpicture}[x=1.02cm,y=1.02cm,font=\small,>=stealth]
\begin{scope}
  \fill[teal!10] (2.8,1.12) circle (1.04);
  \draw[teal,thick] (2.8,1.12) circle (1.04);
  \draw[thin,gray] (0,0)--(3.95,0);
  \draw[dashed] (0,0)--(2.8,1.12);
  \draw[thick,->] (0,0)--(3.52,2.51);
  \draw[copper,thick,->] (21.80:1.47) arc (21.80:35.5:1.47);
  \node[copper] at (28.5:1.78) {\(\phi\)};
  \fill (0,0) circle (1.3pt) node[below] {\(0\)};
  \fill (2.8,1.12) circle (1.3pt) node[below right] {\(\zeta\)};
  \node[above] at (3.52,2.5) {\(\arg z=\theta\)};
  \node at (2,-.76) {(a) A ray in a band};
\end{scope}
\begin{scope}[xshift=10.42cm]
  \fill[black!6] (-4.35,0)--(-3.85,0) arc (180:0:1.6)--(0,0)--(0,2.72)--(-4.35,2.72)--cycle;
  \fill[teal!11] (-.56,1.37) circle (1.03);
  \draw[teal,thick] (-.56,1.37) circle (1.03);
  \draw[thin,gray] (-4.5,0)--(.85,0);
  \draw[thick] (0,0)--(0,2.72);
  \draw[thick] (-3.85,0) arc (180:0:1.6);
  \draw[copper,thick,->] (.43,1.35)--(-.35,1.35);
  \draw[copper,thick,->] (-.78,1.39)--(-1.47,1.10);
  \foreach \xx/\lab in {-3.85/B,-.65/A,0/0}{
   \fill (\xx,0) circle (1.3pt) node[below] {\(\lab\)};
  }
  \node[above left] at (0,2.72) {\(\re z=0\)};
  \node[teal] at (-.62,1.95) {\(D\)};
  \node at (-1.86,-.76) {(b) Two successive sides};
\end{scope}
\end{tikzpicture}
\caption{The angle \(\phi\) is measured from the direction of the center of the developed disk to the ray. In (b) the arrows point from the first band across the common region into the next band.}
\label{fig:bands}
\end{figure}
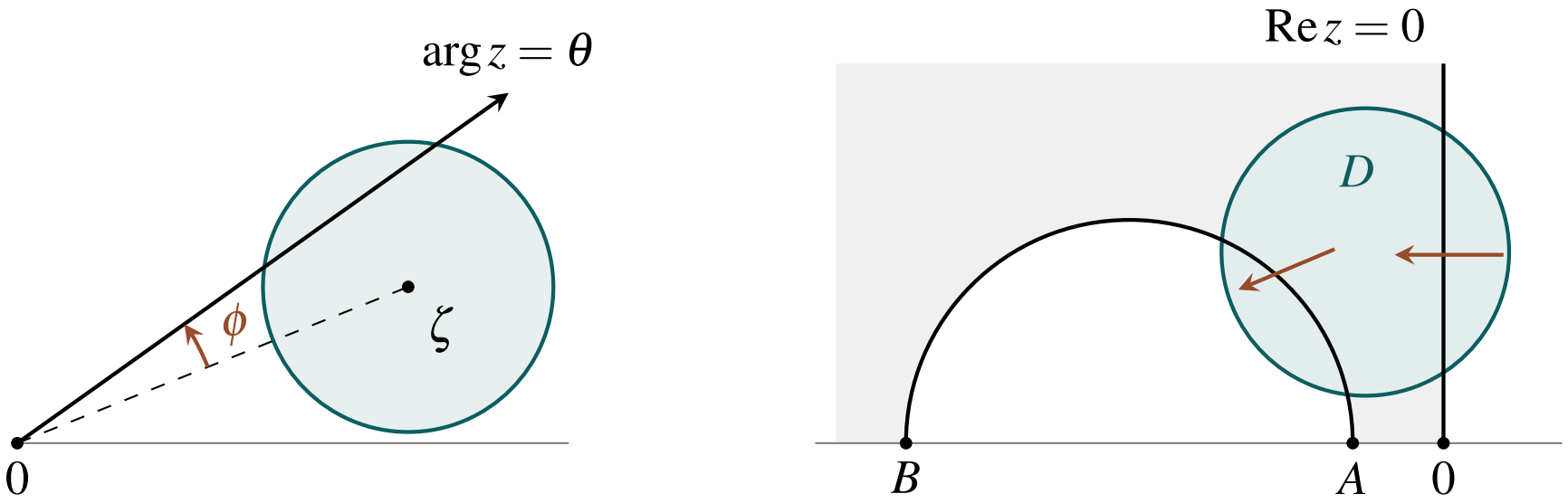

\smallskip
\noindent\emph{From a chain of disks to a general lamination.}
For \(k>0\), lift the cyclic edge path and list its successive contacts as \(x_0,\ldots,x_k=\gamma x_0\), repeating the first contact at the other end of a period. Each pair \(x_{j-1},x_j\) lies on the closure of a single lifted disk \(D\). By Section~\ref{sec:equations}, the inverse of \(\dev|_D\) extends to an inverse branch \(f\) on a neighborhood of \(\dev(\overline D)\). Choose open round disks \(B,B^+\) in the sphere with
\[
          \dev(\overline D)\subset B,\qquad
          \overline B\subset B^+,\qquad
          \overline{B^+}\subset\operatorname{dom} f .
\]

Take weighted multicurves \(\lambda_n\to\lambda\) and keep \(h\) fixed. By continuity of grafting \cite[Sections~4.1--4.2]{Dumas}, the structures \(\operatorname{Gr}_{\lambda_n}h\) converge to \(\operatorname{Gr}_\lambda h\). In smooth marked representatives their normalized developing maps \(\dev_n\) converge to \(\dev\) on compact subsets with their derivatives.

In a chart making \(B^+\) a bounded Euclidean disk, \(g_n=\dev_n\circ f\) converges to the identity in \(C^1(\overline{B^+})\). For large \(n\), \(\norm{\dd g_n-\mathrm{id}}_\infty<1\), so integration along segments gives injectivity on \(\overline{B^+}\). The curves \(g_n(\partial B^+)\) have winding number one about every point of \(\overline B\), by the straight-line homotopy to \(\partial B^+\). Thus \(g_n(B^+)\) contains \(\overline B\). For \(x=x_{j-1},x_j\) we have \(\dev_n(x)\in B\) for large \(n\), and \(g_n(\dev(x))=\dev_n(x)\). Injectivity gives
\[
               (f\circ g_n^{-1})(\dev_n(x))=x .
\]
Thus \((f\circ g_n^{-1})(B)\) is a relatively compact round disk for the approximating structure containing both specified lifts.

These inclusions hold simultaneously for the finitely many pairs. The approximating structures need not carry packings. For their collapse maps \(b_n\) and trees \(T_n\), equivariance and \eqref{eq:bandbound} give
\[
 i(\lambda_n,\gamma)
 \le d_{T_n}(b_n(x_0),\gamma b_n(x_0))
 \le\sum_{j=1}^{k} d_{T_n}(b_n(x_{j-1}),b_n(x_j))\le k\pi .
\]
Continuity of intersection number proves \eqref{eq:bending}. The case \(k=0\) is immediate.

\smallskip
\noindent\emph{Compactness in grafting coordinates.}
Represent a fixed finite filling family of closed curves by edge paths in \(G\), which is possible since the cells are disks. The sum of their intersection numbers is continuous, homogeneous and positive on nonzero measured laminations. Its bounded sublevel sets are compact by compactness of projective measured lamination space. Thus \eqref{eq:bending} bounds \(\lambda\) in a compact set.

By the fixed-lamination theorem of Scannell and Wolf \cite{SW} and invariance of domain, the continuous bijection
\[
          (h,\lambda)\longmapsto
                 (\operatorname{gr}_\lambda h,\lambda)
\]
is a homeomorphism, as in \cite[proof of Proposition~4.3]{SY}. The first coordinate belongs to \(L\) and the second to the compact set just obtained. Applying the inverse and then projective grafting proves the lemma.
\end{proof}

The remaining compactness issue is to control the lifts of the disks and exclude their collapse.

\begin{proposition}\label{prop:compact}
If \(L\subset\T(S)\) is compact, then \(\calK_G[L]\) is compact. In particular \(\pi_\tau\) is proper for every triangulation in Theorem~\ref{thm:main}.
\end{proposition}

\Needspace{11\baselineskip}
\begin{proof}
Given a sequence in \(\calK_G[L]\), pass by Lemma~\ref{lem:grafting} to a subsequence with convergent projective structures and limiting conformal structure \(c\in L\). A local smooth section of marked hyperbolic metrics near \(c\) and the Schwarzian parametrization \cite{Dumas} give smoothly converging representatives on \(S\). After normalization at a fixed base point, the developing maps converge smoothly on compact subsets of \(X\) to a local diffeomorphism. Measure distances and areas in the fixed hyperbolic metric of \(c\) lifted to \(X\).

\smallskip
\noindent\emph{Bounds for the selected lifts.}
At every point of \(X\) there is a projective chart centered there onto the Euclidean ball of radius two, with uniform comparison between the Euclidean and fixed hyperbolic metrics. Indeed, cover \(S\) by finitely many smaller coordinate neighborhoods whose closures lie in projective charts for the limit. Smooth convergence preserves injectivity on these closures and gives uniform upper and lower derivative bounds. Shrinking once more leaves a uniform positive distance to the image boundaries. Recenter and rescale inside this margin and lift the charts.

Center such a chart at any interior point of a lifted disk. Its component through the center is the component of the intersection with the developed round disk, by continuation of the inverse branch. If the developed disk is Euclidean of radius less than \(1/4\), it lies entirely in the chart and the lifted diameter is bounded. In every other case this component contains a Euclidean ball of radius \(1/8\) in the unit ball. If necessary move the center a distance at most \(1/8\) along an inward normal. This argument includes a half-plane and the exterior of a Euclidean disk.

Consequently, unless the diameter is already bounded, the ball of some uniform hyperbolic radius \(R\) about each point of the disk contains area at least \(\epsilon>0\) of that disk. Along a path in the disk choose points at distances \(0,3R,6R,\ldots\) from its first point, up to the distance of the last point. Their \(R\)-balls are disjoint. Since the interior projects injectively, its area is at most \(\Area(S)\). Thus the diameters are uniformly bounded.

Fix a vertex lift \(\tilde v\) and take \(x\) in its disk. Choose two deck transformations whose hyperbolic axes have disjoint endpoint sets. Fixed paths in \(\widetilde G\) from \(\tilde v\) to its two translates bound the two displacements of \(x\), by tangency and the diameter estimate. Bounded displacement confines \(x\) to a bounded neighborhood of each axis. The two closed neighborhoods have compact intersection. Fixed paths to the other chosen lifts now put all selected disks in a single compact subset of \(X\).

\smallskip
\noindent\emph{Exclusion of collapse.}
Pass to a subsequence for which each selected developed disk has convergent spherical center and radius in \(\mathbb S^2\times[0,\pi]\). If a boundary circle shrinks to a point, choose points on the lifted boundaries converging to \(x\in X\). By smooth convergence, on a sufficiently small fixed relatively compact neighborhood of \(x\) the normalized developing maps are eventually injective. Their images contain a fixed spherical ball about the limiting image of \(x\), with uniformly bounded inverse derivatives there. The small circle and its small disk lie in this ball. The local inverse and the lifted boundary agree at the chosen point, hence along the whole circle by uniqueness of continuation. The inverse image of the small disk in this chart is the unique relatively compact side of that curve in the plane \(X\). The lifted disk therefore shrinks to \(x\), excluding the limiting radius~\(\pi\).

For a nondegenerate limiting circle, parametrize the developed disks by smoothly converging \M{} maps from the closed unit disk. Their inverse lifts have images in a common compact set. On that compact set the least singular value of the differential of the limiting developing map has positive minimum. Smooth convergence gives a common lower bound for the sequence. Differentiating the inverse identities successively thus bounds all derivatives of the lifted parametrizations, including at their boundaries. A subsequence converges smoothly. Composition with the limiting developing map gives the prescribed parametrization of the round disk, so the lifted limit is embedded. Equivariance gives these alternatives for every vertex lift. The interiors of any two surviving disks are disjoint: a small closed ball in their intersection would lie in both approximating disks for all large indices by smooth convergence of the embeddings.

Suppose a disk collapses. Let \(W_0\) be the connected component of its vertex in the subgraph of \(\widetilde G\) induced by the collapsed vertices. Tangency implies that the limiting points agree along each edge of \(W_0\), so all its disks collapse to a single point \(x\in X\). If \(W_0\) contained two lifts of one vertex, a nonidentity deck transformation would fix \(x\). Hence \(W_0\) has at most \(v\) vertices.

The neighbors outside \(W_0\) have nondegenerate limiting disks through \(x\). Their tangent half-planes have disjoint interiors, so there are at most two such neighbors. Removing them separates \(W_0\) from the rest of the infinite graph, contrary to Lemma~\ref{lem:connect}.

\smallskip
\noindent\emph{Local finiteness and the marking.}
Let \(D_1,\ldots,D_v\) be the limiting disks for the chosen vertex lifts. For every compact \(C\subset X\) and each \(i\), proper discontinuity gives
\[
   \#\{\gamma\in\Gamma:\gamma\overline D_i\cap C\ne\varnothing\}<\infty .
\]
Thus the limiting family is locally finite. Each prescribed tangency persists, since the two closed disks still meet and their interiors are disjoint. Two prescribed contacts on the same lifted disk cannot coalesce: three nondegenerate disks with disjoint interiors cannot pass through one point.

First draw only the edges of \(\widetilde G\). Use radii in the convergent parametrizations of the chosen representatives and extend by deck transformations. The prescribed contacts converge to the unique contacts of the corresponding pairs, so the radii converge and retain their cyclic order. On \(S\) choose disjoint small disk neighborhoods of the vertices of the limiting graph and disjoint rectangular strips about the parts of its edges outside these neighborhoods. For all large indices the corresponding half-edges meet the same ends of the strips in the same order. An ambient isotopy first matches the incident arcs in the vertex disks and then matches the corresponding arcs in each strip relative to its ends. A loop uses two distinct ends at the same vertex, and parallel edges use separate strips. This proves that the marking persists.

\smallskip
\noindent\emph{Additional contacts.}
Each additional contact gives an edge whose interior misses the prescribed graph, so that interior lies in a single lifted face. In a triangle all three pairs are already adjacent, and two lifted disks cannot have a second contact. In a quadrilateral only a diagonal can be added. Both diagonals cannot occur, since their endpoints alternate on the boundary. If a diagonal occurs, it occurs in every lift by equivariance, since the quadrilaterals form a single orbit.

Now include \emph{all} contacts. Each triangular face of the resulting graph in \(X\) has compact closure and its entire boundary is a simple three-edge cycle: it is either an original lifted triangle or one of the two triangles cut out by a diagonal. Lemma~\ref{lem:triangularface} gives a single interstice with disk closure in each such face, and Section~\ref{sec:orthogonal} identifies its developed image. If the quadrilateral remains unsubdivided, Section~\ref{sec:configG} imposes no condition on its developed image. Thus the limit lies in \(\calK_G[L]\). For \(G=\tau\) this proves compactness of \(\pi_\tau^{-1}(L)\).
\end{proof}

\section{Invariance of the absolute degree}\label{sec:degree}

Connelly and Gortler \cite[Theorem~9.9]{CG} realize a diagonal flip by a continuous deformation of planar packings. Here we compare the signed counts of the two completions at a fixed conformal structure. We construct a compact oriented one-manifold with the completed packings as its boundary. Only the equations near this boundary need remain unperturbed. In particular, we need no path of packings joining the two types of completion.

\subsection{A diagonal flip}
Use the notation of Section~\ref{sec:compact}. The completed triangulations have the same \(m\) and the same ordered vertex set. Order the \(m-1\) retained edges identically and place the diagonal last in each system.

\begin{proposition}\label{prop:flip}
For these orderings, \(d_{\tau_0}+d_{\tau_1}=0\).
\end{proposition}

\begin{proof}
By Sard's theorem choose \(c\in\T(S)\) regular for both \(\pi_{\tau_0}\) and \(\pi_{\tau_1}\). Write \(F_G:\calM_c(V)\to\R^{m-1}\) for the retained equations and \(g_i\) for the function \eqref{eq:gap} of the diagonal of type \(i\), for \(i=0,1\). Put \(\calK=\calK_G(c)\) and let \(\mathcal C_i\subset\calK\) be the finite set of packings completed by the diagonal of type \(i\). These sets are disjoint, and we write \(\mathcal C=\mathcal C_0\sqcup\mathcal C_1\). For each \(i\), forgetting the diagonal marking identifies \(\pi_{\tau_i}^{-1}(c)\) bijectively with \(\mathcal C_i\). The marked quadrilateral and the type \(i\) determine the diagonal and its lifts uniquely (Section~\ref{sec:markings}).

\smallskip
\noindent\emph{A neighborhood of each completion.}
At each point of \(\mathcal C_i\), regularity of \(c\) and Lemma~\ref{lem:regular} imply that \((F_G,g_i)\) is a local diffeomorphism. In these coordinates \(\calK\) is locally the half-line
\begin{equation}\label{eq:halfray}
                        F_G=0,\qquad g_i\ge0 .
\end{equation}
Indeed \(g_i>0\) separates the two disks at the diagonal contact. All other pairs that were disjoint remain disjoint in a sufficiently small neighborhood, by the local finiteness argument in Section~\ref{sec:equations}. At any point of \(\calK\setminus\mathcal C\) the space \(\calK\) is locally the full zero set of \(F_G\). Hence there exists an open set \(O\), disjoint from \(\mathcal C\), such that
\[
                  O\cap F_G^{-1}(0)=\calK\setminus\mathcal C .
\]

\smallskip
\noindent\emph{Perturbation away from the completions.}
Proposition~\ref{prop:compact} and regularity at the completions imply that
\[
       B_0=\{x\in\calK:\operatorname{rank}(\dd F_G)_x<m-1\}
\]
is a compact subset of \(O\). Choose a nonnegative smooth function \(\chi\) with compact support in \(O\), equal to one near \(B_0\), and extend it by zero. For \(y\in\R^{m-1}\) put
\[
       F^y=F_G-\chi y,\qquad
       Z_y=\mathcal C\ \cup\ \{x\in O:F^y(x)=0\}.
\]
Where \(\chi y\ne0\), a zero of \(F^y\) need not represent a packing. Near \(\mathcal C\) the perturbation vanishes and \(Z_y\) agrees with the original half-lines \eqref{eq:halfray}. Since \(\chi\) has compact support in \(O\),
\[
                  Z_y=(\calK\cup\operatorname{supp}\chi)
                                  \cap (F^y)^{-1}(0) .
\]
The right side is closed in a compact set, so \(Z_y\) is compact.

Take \(y\) to be a regular value of \(F_G/\chi\) on \(\{\chi>0\}\), using Sard's theorem. At each zero there, \(\dd F^y=\chi\,\dd(F_G/\chi)\) is surjective. At a zero in \(O\) with \(\chi=0\), we have \(\dd\chi=0\) by nonnegativity, and the point lies in \(\calK\setminus B_0\). The differential is again surjective. Thus \(Z_y\) is a compact one-manifold with boundary \(\mathcal C_0\sqcup\mathcal C_1\).

\smallskip
\noindent\emph{Boundary signs.}
Orient \(Z_y\) by placing a positive tangent \(t\) after lifts under \(\dd F^y\) of the ordered basis of \(\R^{m-1}\). At a point of \(\mathcal C_i\) the last row in the completed system is \(\dd g_i\), so
\[
        \sgn\det\dd(F_G,g_i)=\sgn\bigl(\dd g_i(t)\bigr).
\]
By \eqref{eq:halfray}, \(g_i\) increases in the inward direction. Hence a positive value of \(\dd g_i(t)\) gives a negative boundary sign, and conversely. Summing the boundary signs of the compact oriented one-manifold gives
\[
                    0=-d_{\tau_0}-d_{\tau_1} .
\]
The sign reversal uses the common ordering of the retained edges and the convention that the diagonal equation comes last in both systems. The equality \(|d_{\tau_0}|=|d_{\tau_1}|\) is independent of the two orderings.
\end{proof}

\Needspace{10\baselineskip}
\subsection{Insertion into a triangle}
A face insertion adds an interior vertex to a triangular face and joins it to the three corners. \mbox{Dannenberg} \cite[Lemmas~6.2--6.3]{Dan} proved that this subdivision induces a holonomy-preserving homeomorphism of cross ratio spaces. We insert the disk on the given projective surface and compare local degrees over a fixed conformal structure.

\begin{lemma}\label{lem:stellar}
A face insertion preserves the absolute degree.
\end{lemma}

\begin{proof}
For the chosen face \(f\), we compare the two fibres over a common regular value \(c\).

\smallskip
\noindent\emph{Insertion.}
Number the corners of \(f\) in positive cyclic order, even when their vertex labels coincide. In a lift let \(D_1,D_2,D_3\) be the corresponding disks and \(p_{ij}\) the contact of \(D_i,D_j\). Develop the closed interstice as in Section~\ref{sec:orthogonal}, sending \(p_{12},p_{23},p_{31}\) to \(\infty,1,0\), respectively. The disks become
\[
        \re z<0,\qquad \re z>1,\qquad |z-1/2|<1/2 .
\]
The positively oriented boundary runs from \(\infty\) to \(1\) along \(\re z=1\) with the strip on its left. It thus approaches \(1\) from below, selecting the lower interstice.

A disk in the interstice tangent to both lines has radius \(1/2\) and center on \(\re z=1/2\). External tangency to the third disk forces its center to be \(1/2-\ii\). Its contacts \(-\ii,1-\ii,1/2-\ii/2\) lie in the relative interiors of the three sides. Pull this disk back in every lift of \(f\). Uniqueness gives equivariance.

Along an open side the exterior of the incident disk belongs locally to a single interstice. Thus distinct lifted interstices can meet in their closures only at old contacts. The new closed disks avoid these contacts, so they are pairwise disjoint and each meets just its three prescribed neighbors. They form one locally finite orbit by compactness and proper discontinuity. The three new edges subdivide each lift of \(f\) into three faces with simple triangular boundaries. Lemma~\ref{lem:triangularface} applied to the full tangency graph gives the required interstices.

\smallskip
\noindent\emph{Removal.}
Conversely, remove every lift of the new degree-three disk and all incident edges. The remaining contacts are unchanged, so the remaining graph is the full tangency graph of the surviving disks. At each removed vertex the three incident faces merge into a relatively compact face bounded by the original simple three-edge cycle in \(X\). Lemma~\ref{lem:triangularface} and Section~\ref{sec:orthogonal} recover a single triangular interstice. It contains the removed open disk, which was tangent to its three sides. Uniqueness in the preceding construction proves that removal and insertion are inverse.

\smallskip
\noindent\emph{Local signs.}
Place the new disk variables and the three new equations last, ordering the equations by the chosen corners. The old equations do not involve the new disk, so the derivative is block lower triangular. Fix the old disks and write \(x+\ii y,r\) for the new center and radius. The inversive distances to the half-planes are \(x/r\) and \((1-x)/r\), as in Lemma~\ref{lem:comparison}. Multiplying the three functions in \eqref{eq:gap} by \(r>0\) gives
\[
       x-r,\qquad 1-x-r,\qquad
       (x-1/2)^2+y^2-(r+1/2)^2 .
\]
This rescaling preserves the Jacobian sign at a zero. At \((x,y,r)=(1/2,-1,1/2)\) we obtain
\[
                \det\begin{pmatrix}
                    1&0&-1\\ -1&0&-1\\ 0&2y&-2
                \end{pmatrix}=4y=-4 .
\]
The corner order fixes the sign of \(y\). The change of disk coordinates has constant sign since the \M{} group and the space of bounded Euclidean disks are connected. Thus all local degrees change by the same sign, proving the assertion.
\end{proof}

\Needspace{20\baselineskip}
\subsection{From general to simplicial triangulations}
The lift of \(\tau\) is simplicial, but \(\tau\) itself may have loops or multiple edges. We perform two barycentric subdivisions before applying Pachner's theorem on \(S\). We must realize each subdivision by moves of the types just considered.

\begin{proof}[Proof of Theorem~\ref{thm:degree}]
A barycentric subdivision can be made by the preceding moves. Insert a center in each face. At an old edge \(AB\) let \(C,D\) be the centers of its incident faces. Insert \(M\) in \(ABC\) and flip \(AB\) to \(MD\), as in Figure~\ref{fig:subdivision}. The four triangles about \(M\) give exactly the subdivision at \(AB\). Operations for different old edges use disjoint open subtriangles.

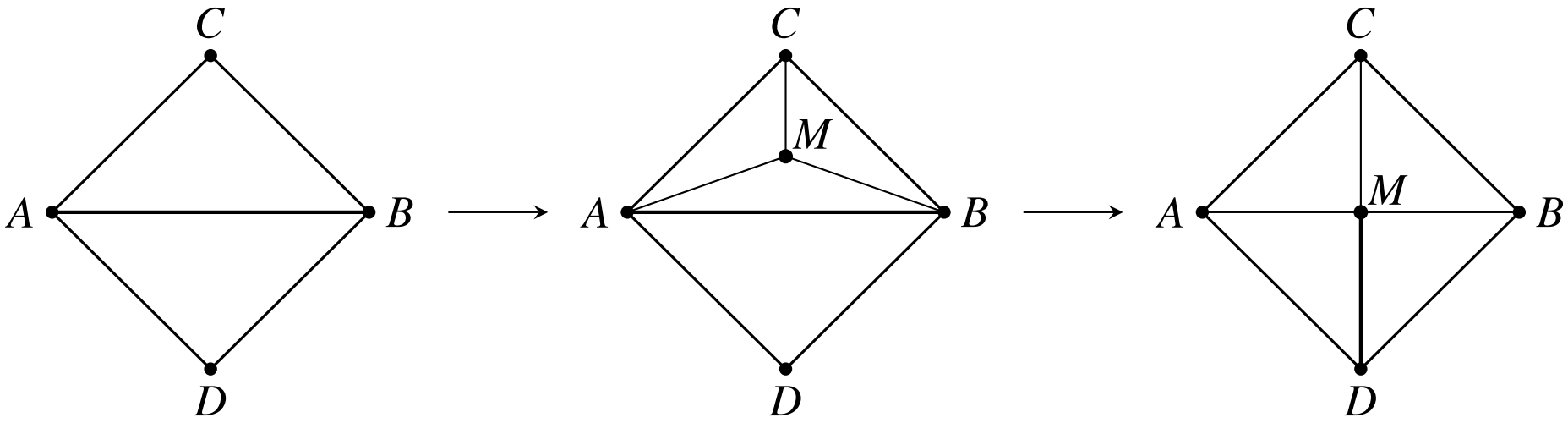
\begin{figure}[htb]
\centering
\begin{tikzpicture}[x=1cm,y=1.25cm,font=\small,line join=round]
\foreach \x/\k in {0/0,4.50/1,9.00/2}{
\begin{scope}[xshift=\x cm]
\draw[semithick] (0,0)--(1.24,.98)--(2.48,0)--(1.24,-.98)--cycle;
\foreach \a/\b/\pos/\name in {0/0/left/A,1.24/.98/above/C,2.48/0/right/B,1.24/-.98/below/D}{
 \fill (\a,\b) circle (1.45pt) node[\pos] {\(\name\)};}
\ifnum\k<2
 \draw[thick] (0,0)--(2.48,0);
\fi
\ifnum\k=1
 \draw (0,0)--(1.24,.35)--(2.48,0) (1.24,.35)--(1.24,.98);
 \fill (1.24,.35) circle (1.6pt) node[above right,inner sep=1.5pt] {\(M\)};
\fi
\ifnum\k=2
 \draw (0,0)--(2.48,0) (1.24,0)--(1.24,.98);
 \draw[thick] (1.24,0)--(1.24,-.98);
 \fill (1.24,0) circle (1.6pt) node[above right,inner sep=1.5pt] {\(M\)};
\fi
\end{scope}}
\draw[->,>=stealth] (3.10,0)--(3.88,0);
\draw[->,>=stealth] (7.60,0)--(8.38,0);
\end{tikzpicture}
\caption{Subdividing an old edge. Insert \(M\) above \(AB\), replace \(AB\) by \(MD\), and isotope \(M\) onto the old edge.}
\label{fig:subdivision}
\end{figure}

The incident old faces are distinct. Otherwise two sides of an oriented triangle would be paired with reversed boundary orientations, and the deck transformation identifying the lifted sides would fix their common vertex. The vertices \(A,B,M,D\) in the lifted quadrilateral are distinct. Each lift of \(M\) acquires exactly one new edge, to a lift of \(D\) to which it was not previously joined. Thus the new lift is simplicial. All four boundary edges are retained. Even if \(A=B\) on \(S\), the labels \(M,D\) are new and distinct from all old labels. Thus the two sets of endpoint labels are disjoint, as required in Section~\ref{sec:compact}. Proposition~\ref{prop:flip} and Lemma~\ref{lem:stellar} apply.

After the first subdivision each small triangle has three distinct vertices, corresponding to cells of three different dimensions, and its closure is embedded. Parallel edges can still have the same endpoints, but each is a different cell. In the second subdivision they receive distinct barycenters. Since the closures of the first subdivision are embedded, each incidence occurs only once. A chain of incident cells therefore determines exactly one simplex, and its vertices recover that chain. The second subdivision is simplicial on \(S\).

Pachner's theorem \cite{Pachner} relates two simplicial triangulations of a closed surface, up to a simplicial isomorphism, by face insertions, their inverses and flips through simplicial triangulations. Each such flip has four distinct vertices. A change of marking induces a commutative square of the two projections with diffeomorphisms on the source and target. It preserves the absolute degree, since the orientations above transform by fixed signs. More explicitly, the disk and point labels are merely permuted and the induced changes in the projective coordinates preserve orientation. If the identifying homeomorphism reverses orientation, conjugate the projective charts as well. Conjugation on the space of disks and on each complex vector space has constant orientation sign. All moves thus preserve \(|d_\tau|\), proving the theorem.
\end{proof}

\begingroup
\interlinepenalty=10000
\phantomsection
\addcontentsline{toc}{section}{Declaration of AI assistance}

\smallskip\noindent\textbf{Declaration of AI assistance}.
The authors used ChatGPT and Codex (OpenAI) to help develop and check the proofs, including that of Lemma~\ref{lem:jumps}, and to correct grammatical errors and polish the English prose. The authors take full responsibility for the manuscript.

\smallskip\noindent\textbf{Data availability}.
No datasets were generated or analysed in this theoretical study.

\smallskip\noindent\textbf{Conflicts of interest}.
The authors declare that they have no conflict of interest.
\par\endgroup

\clearpage
\phantomsection
\addcontentsline{toc}{section}{References}
\begingroup
\small
\raggedright

\endgroup

\bigskip
\noindent\begin{minipage}{\linewidth}
  \small\raggedright
  \paperaddress\par
  \medskip
  \begin{tabular}{@{}l@{\qquad}l@{}}
    \textit{\firstauthor}  & \authormail{\firstemail}\\
    \textit{\secondauthor} & \authormail{\secondemail}
  \end{tabular}
\end{minipage}
\end{document}